\documentclass[11pt]{amsart}

\usepackage[T1]{fontenc}
\usepackage[utf8]{inputenc}
\usepackage{lmodern}
\usepackage{microtype}

\usepackage{amsmath}
\usepackage{amssymb}
\usepackage{amsfonts}
\usepackage{amsthm}
\usepackage{mathtools}
\usepackage{bm}
\usepackage{mathrsfs}
\usepackage{esint}

\allowdisplaybreaks[1]

\usepackage{graphicx}
\usepackage{booktabs}
\usepackage{enumitem}

\usepackage{tikz}
\usetikzlibrary{arrows.meta,calc}

\usepackage[numbers,sort&compress]{natbib}

\usepackage{aliascnt}

\theoremstyle{plain}
\newtheorem{theorem}{Theorem}[section]

\newtheorem{maintheorem}{Theorem}

\newaliascnt{lemma}{theorem}
\newtheorem{lemma}[lemma]{Lemma}
\aliascntresetthe{lemma}

\newaliascnt{proposition}{theorem}
\newtheorem{proposition}[proposition]{Proposition}
\aliascntresetthe{proposition}

\newaliascnt{corollary}{theorem}
\newtheorem{corollary}[corollary]{Corollary}
\aliascntresetthe{corollary}

\newaliascnt{conjecture}{theorem}

\aliascntresetthe{conjecture}

\theoremstyle{definition}

\newaliascnt{definition}{theorem}
\newtheorem{definition}[definition]{Definition}
\aliascntresetthe{definition}

\newaliascnt{assumption}{theorem}

\aliascntresetthe{assumption}

\newaliascnt{example}{theorem}

\aliascntresetthe{example}

\newaliascnt{notation}{theorem}
\newtheorem{notation}[notation]{Notation}
\aliascntresetthe{notation}

\theoremstyle{remark}

\newaliascnt{remark}{theorem}
\newtheorem{remark}[remark]{Remark}
\aliascntresetthe{remark}

\numberwithin{equation}{section}

\newcommand{\R}{\mathbb{R}}

\newcommand{\N}{\mathbb{N}}
\newcommand{\Sn}{\mathbb{S}^{n}}

\newcommand{\Id}{\mathrm{Id}}

\DeclareMathOperator{\Vol}{Vol}
\DeclareMathOperator{\Area}{Area}

\DeclarePairedDelimiterX{\inner}[2]{\langle}{\rangle}{#1,#2}

\newcommand{\dmu}{\mathop{}\!\mathrm{d}\mu}

\usepackage[
    pagebackref=true,
    colorlinks=true,
    linkcolor=blue,
    citecolor=blue,
    urlcolor=blue
]{hyperref}

\usepackage[nameinlink]{cleveref}

\crefname{theorem}{theorem}{theorems}
\Crefname{theorem}{Theorem}{Theorems}
\crefname{lemma}{lemma}{lemmas}
\Crefname{lemma}{Lemma}{Lemmas}
\crefname{proposition}{proposition}{propositions}
\Crefname{proposition}{Proposition}{Propositions}
\crefname{corollary}{corollary}{corollaries}
\Crefname{corollary}{Corollary}{Corollaries}
\crefname{conjecture}{conjecture}{conjectures}
\Crefname{conjecture}{Conjecture}{Conjectures}
\crefname{definition}{definition}{definitions}
\Crefname{definition}{Definition}{Definitions}
\crefname{assumption}{assumption}{assumptions}
\Crefname{assumption}{Assumption}{Assumptions}
\crefname{example}{example}{examples}
\Crefname{example}{Example}{Examples}
\crefname{notation}{notation}{notations}
\Crefname{notation}{Notation}{Notations}
\crefname{remark}{remark}{remarks}
\Crefname{remark}{Remark}{Remarks}

\title[Space-form duality via Euclidean polarity]
{Duality of hypersurfaces in space forms via Euclidean polarity}
\author{Junfang Li}
\address{Department of Mathematics\\
University of Alabama at Birmingham\\
Birmingham, AL 35294}
\email{jfli@uab.edu}

\date{}
\begin{document}
\begin{abstract}
We ask for which warped product metrics
$\epsilon\psi(r)^2dr^2+s(r)^2dz^2$ on a domain of $\R^{n+1}$, written in
Euclidean polar coordinates, the second fundamental form of every
radial graph is a positive multiple of its Euclidean second fundamental
form. For $n\geq2$ the answer consists exactly of the constant
curvature metrics
$\epsilon\,dr^2/(\epsilon+\kappa r^2)^2+r^2dz^2/(\epsilon+\kappa r^2)$,
that is, of the projective charts of Euclidean space, of hyperbolic
space (Beltrami--Klein model), of an open hemisphere (gnomonic chart)
and of a patch of de Sitter space. In these charts the space-form
geometry of a convex hypersurface is an explicit function of its
Euclidean support function, and substituting the polar relation
$\widehat r=1/u$ exchanges the curvature and signature parameters. In
this way a single calculation recovers the classical dualities between
hypersurfaces in hyperbolic and de Sitter space and between
hypersurfaces in open hemispheres, with the lower order quantities, the
normal orientations and the enclosed regions kept explicit: the polar
map inverts the shape operator, interchanges the generalized support
function and the conformal factor, and transforms curvature equations
and normal speeds by an explicit substitution rule. 

As applications we pair the locally constrained curvature and inverse-curvature flows in
space forms, prove that a
curvature flow in the sphere converges under the polar counterpart of
the horo-convexity condition of Pan and Scheuer, and revisit the
quermassintegral identities of Hu and Li for hyperbolic--de Sitter
polar pairs: we observe that the de Sitter volume of the dual body is
the invariant measure of the hyperplanes meeting the body, and give an elementary
proof of the identities in the projective chart that does not use the
convergence of a curvature flow.
\end{abstract}

\maketitle

\section{Introduction}
\label{sec:introduction}

\subsection{Motivation}

A smooth, uniformly convex hypersurface $M=\partial\Omega$ in
$\R^{n+1}$ enclosing the origin can be described in two ways: by its
radial function $r(z)$, $z\in\Sn$, or by its support function $u(y)$,
where $y\in\Sn$ is the outer unit normal. Euclidean polarity exchanges
the two descriptions. The polar body $\Omega^*$ has radial function
$\widehat r=1/u$, and its boundary point in the direction $y$ is
\[
       \widehat x=\frac{y}{u(y)}.
\]
Curvature enters the radial and the support-function descriptions in
different ways, and the exchange turns principal curvatures into
principal radii.

The aim of this paper is to explain how this Euclidean mechanism
produces the dualities between non-Euclidean space forms, and to make
the resulting dictionary explicit enough to be used for curvature
equations and flows. The dictionary supports the following guiding
principle.

\medskip
\noindent\textbf{Polar pair principle.} \emph{A smooth strictly convex
body in $\mathbb H^{n+1}$ and its polar, a closed spacelike strictly
convex hypersurface in de Sitter space together with the region it
bounds with the limiting slice, determine each other. Their geometry
should be studied jointly: quantities, equations and inequalities are
best formulated for the polar pair rather than for either member
alone.}

\medskip
Concretely, polarity is a bijection between the two classes
(Theorem~\ref{mainthm:B}), and it converts each piece of data on one
side into an explicit piece of data on the other: principal curvatures
into principal radii, the generalized support function into the
conformal factor, the $k$-th curvature integral into the $(n-k)$-th,
curvature equations and flows into dual ones
(Theorem~\ref{mainthm:C}), and the quermassintegrals of the body into
those of the de Sitter region
(Section~\ref{sec:blaschke-santalo}). A statement about one member is
therefore a statement about the other. Some facts, however, are seen
only on the pair: the de Sitter volume of the dual region is a
quantity of integral geometry of the hyperbolic body
(Proposition~\ref{prop:crofton}), and the quermassintegral identities
of Hu and Li (Theorem~\ref{thm:quermass-polar-identity}) express
combinations of both members that are invariant, although neither
member's quermassintegrals are. The de Sitter region is not a convex
body, so the principle concerns the pair, not a convex body theory in
de Sitter space by itself. The same principle applies to a convex body
in an open hemisphere and its polar, which lie in the same space; this
is how Theorem~\ref{mainthm:D} below is obtained from a theorem on the
polar hypersurface.

Polar pairs have long been used as a method. Gerhardt regards a
curvature equation in the sphere and its polar as dual problems, and
solves a contracting flow and its polar expanding flow simultaneously,
proving each estimate on the member where it is
easier~\cite[Section~4]{GerhardtSphere}; see~\cite{YuDual} for the
hyperbolic--de Sitter case, and~\cite{GaoHugSchneider2003,HuLi2023} for
quermassintegrals of polar pairs. The principle asks in addition that
functionals and inequalities be formulated on the pair.

To build this dictionary one needs a model of the space
form on a domain of $\R^{n+1}$ in which the space-form geometry of a
hypersurface can be read off from its Euclidean geometry. Since
Euclidean polarity is built on the radial structure of $\R^{n+1}$, it
is natural to look among warped products over that structure.
Consider
\[
    \bar g=\epsilon\psi(r)^2dr^2+s(r)^2dz^2,
    \qquad \epsilon=\pm1,
\]
on a domain of $\R^{n+1}$, written in Euclidean polar coordinates
$x=rz$. For which $\psi$ and $s$ is the second fundamental form of
every radial graph a positive multiple of its Euclidean second
fundamental form? The answer, Theorem~\ref{mainthm:A} below, singles
out the projective charts of the space forms. In these charts the
geometry of a convex hypersurface is encoded in its Euclidean support
function, and the substitution $u=1/\widehat r$ then produces the
duality of Theorem~\ref{mainthm:B} by a direct calculation.

\subsection{Main results}

Throughout, $u=\langle x,\mathbf n\rangle_E$ denotes the Euclidean
support value of a hypersurface at $x$, where $\mathbf n$ is its
Euclidean outward unit normal.

\begin{maintheorem}[Characterization of the charts]
\label{mainthm:A}
Let $n\geq2$, and let $\bar g=\epsilon\psi(r)^2dr^2+s(r)^2dz^2$,
with $\psi,s>0$, on an annular domain of $\R^{n+1}$. The second
fundamental form of every radial graph (spacelike if $\epsilon=-1$)
is a positive multiple of its Euclidean second fundamental form if
and only if, after a dilation of $r$,
\begin{equation}
    \bar g
    =\frac{\epsilon\,dr^2}{(\epsilon+\kappa r^2)^2}
    +\frac{r^2\,dz^2}{\epsilon+\kappa r^2}
    \label{eq:intro-metric}
\end{equation}
for some $\kappa\in\R$. This metric has constant sectional curvature
$\kappa$. Its domain $\{\epsilon+\kappa|x|^2>0\}$ is nonempty only
when $\operatorname{sgn}\epsilon+\operatorname{sgn}\kappa\geq0$, and
it is then a chart $\N(\kappa,\epsilon)$ of Euclidean space, of
hyperbolic space (Beltrami--Klein model), of an open hemisphere
(gnomonic chart), or of a patch of de Sitter space. Moreover, in
$\N(\kappa,\epsilon)$, every hypersurface with $u>0$ (spacelike if
$\epsilon=-1$) satisfies
\begin{equation}
    h^N=\frac{h^E}{\sqrt{\epsilon+\kappa|x|^2}\,
                   \sqrt{\epsilon+\kappa u^2}},
    \label{eq:intro-comparison}
\end{equation}
and the totally geodesic submanifolds of every dimension with
nondegenerate induced metric are the pieces of affine subspaces.
\end{maintheorem}

Theorem~\ref{mainthm:A} is a warped-product counterpart of Beltrami's
theorem~\cite{Beltrami1865} and of Cartan's axiom of
planes~\cite{Cartan1946}; its point is an elementary proof that covers
the Lorentzian case and yields the explicit factor
\eqref{eq:intro-comparison} (Remark~\ref{rem:beltrami}). In particular,
anti-de Sitter and Minkowski space do not occur, and a domain in
$\N(\kappa,1)$ is convex exactly when it is Euclidean convex. For
hyperbolic space in the Klein model, \eqref{eq:intro-comparison} is
known and has been used for curvature
flows~\cite{AndrewsWei2018,WeiYangZhou2024}.

By \eqref{eq:intro-comparison}, every geometric quantity of a convex
hypersurface in $\N(\kappa,\epsilon)$ (the induced metric, the shape
operator $\mathcal W$, the generalized support function $\bar u$ and
the conformal factor $\zeta$) is an explicit function of its
Euclidean support function $u$ and of the first two derivatives of
$u$. Writing the inverse shape operator in these terms and
substituting $u=1/\widehat r$, one obtains the shape operator of a
radial graph in a space form whose curvature and signature parameters
are interchanged.

\begin{maintheorem}[Polar duality]
\label{mainthm:B}
Let $\kappa,\epsilon\in\{1,-1\}$ with $\kappa+\epsilon\geq0$, and
set $\widehat\kappa=\epsilon$, $\widehat\epsilon=\kappa$. Let
$\Omega$ be a Euclidean convex body of class $C^2_+$ containing the
origin in its interior, with $M=\partial\Omega\subset\N(\kappa,\epsilon)$,
spacelike if $\epsilon=-1$. Then $\widehat M=\partial\Omega^*$ lies
in $\N(\widehat\kappa,\widehat\epsilon)$, spacelike if
$\widehat\epsilon=-1$, and the polar map
$P(x)=\mathbf n(x)/u$ satisfies
\[
    P^*\widehat h=h,
    \qquad
    P^*\widehat g=g(\mathcal W\cdot,\mathcal W\cdot),
    \qquad
    P^*\widehat{\mathcal W}=\mathcal W^{-1},
\]
\[
    \widehat\zeta\circ P=\bar u,
    \qquad
    \widehat{\bar u}\circ P=\zeta,
    \qquad
    \widehat r\circ P=\frac1u,
    \qquad
    \widehat u\circ P=\frac1r .
\]
In particular, the principal curvatures at corresponding points are
reciprocal, and
\[
    \int_M\sigma_k(\mathcal W)\,\dmu_g
    =\int_{\widehat M}\sigma_{n-k}(\widehat{\mathcal W})
       \,\dmu_{\widehat g},
    \qquad 0\leq k\leq n.
\]
\end{maintheorem}

Thus an open hemisphere is dual to an open hemisphere, and hyperbolic
space is dual to de Sitter space; in the latter case the first
hypersurface lies inside the Klein ball and the second outside it.
These dualities are classical. In the chart, Euclidean polarity with
respect to the unit sphere is the projective polarity with respect to
the absolute, and the hyperbolic--de Sitter duality obtained from it
is a standard tool for polyhedra~\cite{HodgsonRivin1993,Schlenker1998}; see
Fillastre and Seppi~\cite{FillastreSeppi2019} for a projective treatment
of these model spaces and their dualities, and Besau and
Werner~\cite{BesauWerner2023} for duality of convex bodies in spherical,
hyperbolic and de Sitter space.
For smooth hypersurfaces the Gauss map duality and the inversion of
the shape operator are due to Gerhardt~\cite{GerhardtBook,GerhardtSphere}
in the sphere and in hyperbolic space; see also Yu~\cite{YuDual} and
Hu--Li~\cite{HuLi2023}. What Theorem~\ref{mainthm:B} adds is a
derivation inside one chart of each space, uniform in the three pairs,
in which the lower order quantities $\bar u$, $\zeta$, $r$, $u$ are
carried along. By Theorem~\ref{mainthm:A}, among warped products over
the Euclidean radial structure the charts $\N(\kappa,\epsilon)$ are the
only ones in which the second fundamental forms are related in this
way. The lower order identities are what turns the duality into a
substitution rule for curvature equations and normal speeds. For a
function $f=f(\mathcal W,\bar u,\zeta,r,u,\mathbf n,z)$, symmetric in
the principal curvatures, put
\[
    f^\vee
    :=f\bigl(
        \widehat{\mathcal W}^{-1},
        \widehat\zeta,
        \widehat{\bar u},
        \widehat u^{-1},
        \widehat r^{-1},
        \widehat z,
        \widehat{\mathbf n}
    \bigr).
\]
The normal $\nu$ below is the one for which \eqref{eq:intro-comparison}
holds; it is outward in the Riemannian models and future directed in
de Sitter space.

\begin{maintheorem}[Dual equations and flows]
\label{mainthm:C}
Under the assumptions of Theorem~\ref{mainthm:B}, $f=0$ on $M$ if
and only if $f^\vee=0$ on $\widehat M$. For a smooth admissible
family $M(t)$, the flow
\[
    \partial_tX=\epsilon f\nu
\]
is equivalent, up to time-dependent reparametrization and with the
same time variable, to
\[
    \partial_t\widehat X=-\widehat\epsilon f^\vee\widehat\nu .
\]
If $\partial f/\partial\lambda_i<0$, both flows are strictly forward
parabolic. In particular, if $F$ is positive, symmetric, increasing
and homogeneous of degree one on the positive cone, and
$G(\mu):=1/F(\mu_1^{-1},\ldots,\mu_n^{-1})$, $c_F=F(1,\ldots,1)$,
$c_G=1/c_F$, then the locally constrained flows~\cite{GuanLi2015,BrendleGuanLi,GuanLi2026}
\[
    \partial_tX=\epsilon\bigl(c_F\zeta-F(\mathcal W)\bar u\bigr)\nu
    \quad\text{and}\quad
    \partial_t\widehat X=\widehat\epsilon\Bigl(
        \frac{\widehat\zeta}{G(\widehat{\mathcal W})}
        -\frac{\widehat{\bar u}}{c_G}\Bigr)\widehat\nu
\]
are dual to each other.
\end{maintheorem}

For instance, the curvature flow with $F=\sigma_{k+1}/\sigma_k$ is
dual to the inverse-curvature flow with
$\sigma_{n-k}/\sigma_{n-k-1}$. In the sphere this gives a convergence
theorem for a curvature flow from one for an inverse-curvature flow.
Pan and Scheuer~\cite{PanScheuer2025} introduced a spherical
horo-convexity condition and proved convergence of the
locally constrained inverse-curvature flow under it; they also note that
in the sphere the two types of locally constrained flows are equivalent
for convex hypersurfaces by duality. On the polar
hypersurface their condition becomes an upper bound for the principal
curvatures, and their theorem transfers to the curvature flow studied
in~\cite{CGLS}.

\begin{maintheorem}[A curvature flow in the sphere]
\label{mainthm:D}
Let $M_0\subset\mathbb S^{n+1}_+$ be a smooth closed strictly convex
hypersurface enclosing the pole, with
\[
    (1-\zeta)\mathcal W\leq\bar u\,\mathrm{Id}.
\]
Let $F$ be a smooth symmetric curvature function on the positive
cone, homogeneous of degree one, with $F_i>0$ and $F(\mathrm{Id})=1$,
and suppose that $F$ and $G$ are concave. Then the flow
$\partial_tX=(\zeta-\bar uF)\nu$ starting from $M_0$ exists for all
time, remains strictly convex and satisfies the same bound, and
converges smoothly to a geodesic sphere centered at the pole.
\end{maintheorem}

Strict convexity alone does not suffice: for the normalized quotients
$F=c_{n,k}^{-1}\sigma_{k+1}/\sigma_k$, $c_{n,k}=(n-k)/(k+1)$,
$1\leq k\leq n-1$, Luo, Wei and
Zhou~\cite[Proposition~A.1]{LuoWeiZhou2026} construct strictly convex
initial data for which the curvature of this flow blows up in finite
time; see Remark~\ref{rem:condition-S}.

\medskip
\noindent\textbf{Hyperbolic--de Sitter quermassintegrals.}
For a smooth strictly convex body $\Omega\subset\mathbb H^{n+1}$, Hu
and Li~\cite[Theorem~1.2]{HuLi2023} proved a complete family of
identities between the quermassintegrals of $\Omega$ and those of its
dual body in de Sitter space, the region between the polar
hypersurface and the slice $t=0$. In the chart this dual body is
$\widehat\Omega=\R^{n+1}\setminus\Omega^*$, and in the normalization of
Section~\ref{subsec:quermassintegral-normalization} the top identity
reads
\begin{equation}
    \mathcal A_{n-1}(\Omega)=n\Vol(\widehat\Omega).
    \label{eq:intro-dual-volume}
\end{equation}
The identities also yield the Blaschke--Santal\'o type inequality of
Gao, Hug and Schneider~\cite{GaoHugSchneider2003} in hyperbolic space,
derived from them in~\cite[(1.18)]{HuLi2023}.

Section~\ref{sec:blaschke-santalo} adds two observations. First, the
polar correspondence identifies the de Sitter chart with the space of
totally geodesic hyperplanes of $\mathbb H^{n+1}$ not through the
origin, and the de Sitter volume with the invariant measure on that
space; $\widehat\Omega$ is the set of hyperplanes meeting $\Omega$
(Proposition~\ref{prop:crofton}). Hence $\Vol(\widehat\Omega)$ does
not depend on the choice of the origin in the chart, in accordance with
the intrinsic definition of the dual body in the hyperboloid
model~\cite[Remark~7]{HuLi2023}, and
\eqref{eq:intro-dual-volume} is a form of Santal\'o's Crofton formula
in hyperbolic space~\cite{Santalo1976,GallegoNaveiraSolanes2004}. For
hyperbolic simplices this interpretation of the dual volume is due to
Santal\'o and Su\'arez-Peir\'o~\cite{SuarezPeiro2000}. Hu and
Li~\cite[Section~3]{HuLi2023} ask for an integral-geometric theory of
quermassintegrals of spacelike domains in de Sitter space; the proposition
concerns only the volume of the dual body. Second, we prove the identities of Hu
and Li in the projective chart, fixing the constants along an explicit
path of support functions to a centered ball, so that no convergence
theorem for a curvature flow is needed
(Theorem~\ref{thm:quermass-polar-identity}). The same argument gives
the constants explicitly, as multiples of the de Sitter quermassintegrals
of the totally geodesic slice polar to the origin, and its case $k=n$ is the
Gauss--Bonnet--Chern formula $\mathcal A_n(\Omega)=|\mathbb S^n|$ together
with a de Sitter counterpart (Corollary~\ref{cor:gbc}).

\subsection{Organization}

Section~\ref{sec:euclidean-preliminaries} recalls Euclidean convex
geometry. Section~\ref{sec:projective-coordinates} proves
Theorem~\ref{mainthm:A} (Theorem~\ref{thm:characterization},
Propositions~\ref{prop:models} and~\ref{prop:second-fundamental-comparison},
Theorem~\ref{thm:totally-geodesic-correspondence}).
Section~\ref{sec:conformal-support}
expresses the space-form geometry through the Euclidean radial and
support functions. Section~\ref{sec:spaceform-duality} proves
Theorem~\ref{mainthm:B} (Theorems~\ref{thm:polar-duality}
and~\ref{thm:dual-curvature-integrals}).
Section~\ref{sec:dual-pdes} proves Theorem~\ref{mainthm:C}
(Theorem~\ref{thm:dual-equations-flows},
Propositions~\ref{prop:dual-parabolicity}
and~\ref{prop:dual-guan-li-models}), and Section~\ref{sec:dual-horo}
proves Theorem~\ref{mainthm:D}.
Section~\ref{sec:blaschke-santalo} treats the hyperbolic--de Sitter
quermassintegrals (Proposition~\ref{prop:crofton},
Theorem~\ref{thm:quermass-polar-identity} and
Corollary~\ref{cor:gbc}). Readers interested only in
the applications can start with Section~\ref{sec:spaceform-duality}.

\medskip

\textbf{AI Disclosure.} 
AI assistance was used solely for grammar checking and improving exposition.
\section{Convex bodies and hypersurface parametrizations in 
\texorpdfstring{\( \mathbb R^{n+1} \)}{Euclidean space}}
\label{sec:euclidean-preliminaries}

We recall the radial and support-function descriptions of convex
bodies and Euclidean polarity; our reference is
Schneider~\cite{schneider1993}. In this section all quantities are
Euclidean. We write $e$ for the standard metric on $\Sn$ and
$\widetilde\nabla$ for its Levi--Civita connection.

\subsection{Radial functions, support functions, and polarity}
\label{subsec:euclidean-polarity}

Let $\mathcal K_o^{n+1}$ denote the class of compact convex
bodies in $\R^{n+1}$ containing the origin in their interiors.
For $\Omega\in\mathcal K_o^{n+1}$, its radial function and
support function on $\Sn$ are
\begin{align}
    r_\Omega(z)
    &:=
    \max\{t\geq0:tz\in\Omega\},
    \qquad z\in\Sn,
    \label{eq:euclidean-radial-function}\\
    u_\Omega(y)
    &:=
    \max_{x\in\Omega}\langle x,y\rangle_E,
    \qquad y\in\Sn.
    \label{eq:euclidean-support-function}
\end{align}
Both functions are positive. The radial function reconstructs
the body by
\[
    \Omega
    =
    \{tz:z\in\Sn,\ 0\leq t\leq r_\Omega(z)\},
\]
whereas the support function gives
\begin{equation}
    \Omega
    =
    \bigcap_{y\in\Sn}
    \{x\in\R^{n+1}:
        \langle x,y\rangle_E\leq u_\Omega(y)\}.
    \label{eq:support-halfspaces}
\end{equation}

The Euclidean polar body of $\Omega$ is
\begin{equation}
    \Omega^*
    :=
    \{v\in\R^{n+1}:
        \langle x,v\rangle_E\leq1
        \text{ for every }x\in\Omega\}.
    \label{eq:euclidean-polar-body}
\end{equation}
Then $\Omega^*\in\mathcal K_o^{n+1}$, $(\Omega^*)^*=\Omega$, and the
gauge function of each body is the positively homogeneous extension of
the support function of the other~\cite{schneider1993}.
Restricting to $\Sn$ gives
\begin{equation}
    r_{\Omega^*}(y)=\frac1{u_\Omega(y)},
    \qquad
    u_{\Omega^*}(z)=\frac1{r_\Omega(z)}.
    \label{eq:radial-support-polarity}
\end{equation}

We say that $\Omega$ is of class $C^2_+$ if its boundary
is $C^2$ and its Euclidean principal curvatures are positive
with respect to the outward unit normal. In this case,
$\Omega^*$ is also of class $C^2_+$.

\begin{proposition}[Polar correspondence]
\label{prop:euclidean-polar-correspondence}
Let $\Omega\in\mathcal K_o^{n+1}$ be of class $C^2_+$,
and set
\[
    M:=\partial\Omega,
    \qquad
    \widehat M:=\partial\Omega^*.
\]
Let $\mathbf n(x)$ be the Euclidean outward unit normal
of $M$ at $x$. Then the map
\begin{equation}
    P:M\longrightarrow\widehat M,
    \qquad
    P(x)=\widehat x
    :=
    \frac{\mathbf n(x)}
    {u_\Omega(\mathbf n(x))}
    \label{eq:euclidean-polar-map}
\end{equation}
is a $C^1$ diffeomorphism. At corresponding points,
\begin{equation}
    \langle x,\widehat x\rangle_E=1,
    \qquad
    \frac{\widehat x}{|\widehat x|}
    =\mathbf n(x),
    \qquad
    \widehat{\mathbf n}(\widehat x)
    =\frac{x}{|x|},
    \label{eq:polar-normal-radial-exchange}
\end{equation}
where $\widehat{\mathbf n}$ is the Euclidean outward
unit normal of $\widehat M$. Applying the same construction
to $\Omega^*$ gives the inverse of $P$.
\end{proposition}

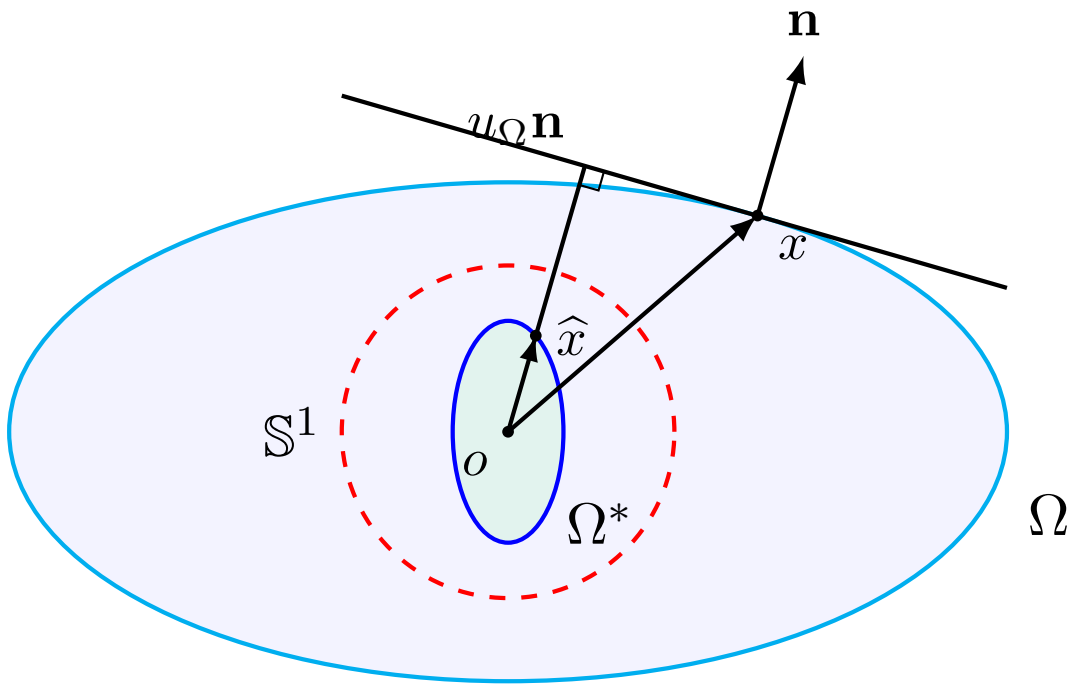
\begin{figure}[tbp]
\centering
\begin{tikzpicture}[scale=1.1]
  \fill[blue, fill opacity=0.05] (0,0) ellipse (3cm and 1.5cm);
  \draw[cyan, thick] (0,0) ellipse (3cm and 1.5cm);
  \fill[green, fill opacity=0.07] (0,0) ellipse (0.333cm and 0.667cm);
  \draw[blue, thick] (0,0) ellipse (0.333cm and 0.667cm);
  \draw[red, dashed, thick] (0,0) circle (1);
  \node at (3.25,-0.5) {$\Omega$};
  \node at (0.55,-0.55) {$\Omega^*$};
  \node at (-1.3,0) {$\mathbb S^1$};
  \draw[thick, domain=-1:3] plot (\x, {-0.289*\x + 1.732});
  \draw[-latex, thick] (0,0) -- (1.5,1.3);
  \draw[thick] (0,0) -- (0.462,1.599);
  \draw[-Latex] (0,0) -- (0.1667,0.578);
  \draw[-latex, thick] (1.5,1.3) -- (1.777,2.261);
  \draw (0.429,1.484) -- (0.544,1.451) -- (0.577,1.566);
  \fill (0,0) circle (1pt) node[below left] {\small $o$};
  \fill (1.5,1.3) circle (1pt) node[below right] {\small $x$};
  \fill (0.1667,0.578) circle (1pt) node[right] {\small $\widehat x$};
  \node[above left] at (0.462,1.599) {\small $u_\Omega\mathbf n$};
  \node[above] at (1.777,2.261) {\small $\mathbf n$};
\end{tikzpicture}
\caption{The polar correspondence $x\mapsto\widehat x$ for an
ellipse with semiaxes $3$, $3/2$ and its polar ellipse with
semiaxes $1/3$, $2/3$. The point $u_\Omega\mathbf n$ is the foot of the
perpendicular from $o$ to the tangent line; the dashed circle is the
unit circle.}
\label{fig:conjugate-map}
\end{figure}

\begin{proof}
Put $y=\mathbf n(x)$, so that $\langle x,y\rangle_E=u_\Omega(y)$ and
$\langle p,y/u_\Omega(y)\rangle_E\leq1$ for $p\in\Omega$, with
equality at $p=x$. Hence $\widehat x\in\partial\Omega^*$ and
$\langle x,\widehat x\rangle_E=1$. Since $\langle x,v\rangle_E\leq1$
for every $v\in\Omega^*$, $x$ is an outward normal of $\Omega^*$ at
$\widehat x$; this gives the last identity, and shows that the
construction for $\Omega^*$ maps $\widehat x$ back to $x$. See
Figure~\ref{fig:conjugate-map}.
\end{proof}

\subsection{Radial parametrization}
\label{subsec:euclidean-radial-parametrization}

A positive function $r\in C^2(\Sn)$ defines a radial graph
\[
    X(z)=r(z)z
\]
and the associated star body
\[
    \Omega
    =
    \{tz:z\in\Sn,\ 0\leq t\leq r(z)\}.
\]
No convexity is assumed in this subsection.

Choose local coordinates $z^i$ on $\Sn$, and write
\[
    r_i:=\widetilde\nabla_i r,
    \qquad
    r_{ij}:=\widetilde\nabla_i\widetilde\nabla_j r,
    \qquad
    r^i:=e^{ij}r_j.
\]
We identify $\widetilde\nabla r$ with its Euclidean tangent
vector along the unit sphere.

\begin{proposition}[Euclidean radial parametrization]
\label{prop:euclidean-radial-parametrization}
For the radial graph $X(z)=r(z)z$, the Euclidean outward
unit normal and its support value are
\begin{equation}
    \mathbf n(z)
    =
    \frac{rz-\widetilde\nabla r}
    {\sqrt{r^2+|\widetilde\nabla r|^2}},
    \qquad
    \langle X(z),\mathbf n(z)\rangle_E
    =
    \frac{r^2}{\sqrt{r^2+|\widetilde\nabla r|^2}}.
    \label{eq:euclidean-radial-normal}
\end{equation}
With the convention
$h^E_{ij}=\langle D^0_{X_i}\mathbf n,X_j\rangle_E$, its second
fundamental form is
\begin{equation}
    h^E_{ij}
    =
    \frac{
        -rr_{ij}+2r_ir_j+r^2e_{ij}
    }{\sqrt{r^2+|\widetilde\nabla r|^2}}.
    \label{eq:euclidean-radial-second-form}
\end{equation}
\end{proposition}

\begin{proof}
With $z_i=\partial_iz$ one has $X_i=r_iz+rz_i$, so
$rz-\widetilde\nabla r$ is an outward normal. The second fundamental
form is the case $\epsilon=1$, $\psi=1$, $s=r$ of
Lemma~\ref{lem:warped-second-form} below.
\end{proof}

If $\Omega$ is convex, the support value in
\eqref{eq:euclidean-radial-normal} equals $u_\Omega(\mathbf n(z))$.
Note that $r_\Omega$ is evaluated at the radial direction $z$ and
$u_\Omega$ at the normal direction.

\subsection{Euclidean normal parametrization}
\label{subsec:euclidean-normal-parametrization}

Let $\Omega\in\mathcal K_o^{n+1}$ be of class $C^2_+$.
Its Euclidean Gauss map
\[
    \mathbf n:\partial\Omega\longrightarrow\Sn
\]
is a $C^1$ diffeomorphism. We use its inverse to parametrize
$M=\partial\Omega$, writing
\[
    X(y):=\mathbf n^{-1}(y),
    \qquad
    u(y):=u_\Omega(y),
    \qquad y\in\Sn.
\]
In this parametrization the outward unit normal is simply
$y$.

Choose local coordinates $y^a$ on $\Sn$. Write
\[
    u_a:=\widetilde\nabla_a u,
    \qquad
    u_{ab}:=\widetilde\nabla_a\widetilde\nabla_b u,
    \qquad
    u^a:=e^{ab}u_b.
\]

\begin{proposition}[Euclidean normal parametrization]
\label{prop:euclidean-normal-parametrization}
The support function determines the immersion by
\begin{equation}
    X(y)=u(y)y+\widetilde\nabla u(y).
    \label{eq:support-reconstruction}
\end{equation}
The Euclidean second fundamental form in these coordinates is
\begin{equation}
    h^E_{ab}=u_{ab}+ue_{ab},
    \label{eq:euclidean-normal-second-form}
\end{equation}
and
\begin{equation}
    |X(y)|^2=u^2+|\widetilde\nabla u|^2.
    \label{eq:support-distance-identity}
\end{equation}
\end{proposition}

\begin{proof}
Differentiating $u=\langle X,y\rangle_E$ gives
$u_a=\langle X,y_a\rangle_E$, which is
\eqref{eq:support-reconstruction}; differentiating once more gives
$X_a=(u_{ab}+ue_{ab})e^{bc}y_c$, from which the remaining formulas
follow. See~\cite{schneider1993}.
\end{proof}

The eigenvalues of $e^{ac}h^E_{cb}$ are the Euclidean principal radii
of curvature. Conversely, if $u\in C^2(\Sn)$ is positive and
$u_{ab}+ue_{ab}>0$, then $u$ is the support function of a unique body
$\Omega\in\mathcal K_o^{n+1}$ of class $C^2_+$, given by
\eqref{eq:support-halfspaces}, with inverse Gauss parametrization
\eqref{eq:support-reconstruction}~\cite{schneider1993}.

\begin{corollary}[Parametrizations under polarity]
\label{cor:polar-parametrizations}
Let $X(y)=uy+\widetilde\nabla u$ be the Euclidean normal
parametrization of $\partial\Omega$. Then the corresponding
point of $\partial\Omega^*$ is
\begin{equation}
    \widehat X(y)=\frac{y}{u(y)}.
    \label{eq:polar-radial-parametrization}
\end{equation}
Thus the Euclidean normal parameter of $\partial\Omega$
is the radial parameter of $\partial\Omega^*$.
The Euclidean normal of the polar hypersurface at this
point is
\begin{equation}
    \widehat{\mathbf n}(\widehat X(y))
    =
    \frac{uy+\widetilde\nabla u}
    {\sqrt{u^2+|\widetilde\nabla u|^2}}.
    \label{eq:polar-normal-in-support}
\end{equation}
\end{corollary}

\begin{proof}
Both assertions follow from
Proposition~\ref{prop:euclidean-polar-correspondence}
and \eqref{eq:support-reconstruction}.
\end{proof}

This exchange of normal and radial parametrizations is the Euclidean
mechanism underlying the space-form duality.

\section{Warped products with proportional second fundamental forms}
\label{sec:projective-coordinates}

We look for semi-Riemannian warped product metrics on domains of
$\R^{n+1}$ in which the second fundamental form of every radial
graph is a positive multiple of its Euclidean second fundamental
form. We show that this condition forces constant sectional
curvature, list the resulting models, and then rewrite the
comparison in terms of the Euclidean support function. The last
subsection gives a coordinate-free explanation of the comparison
and the totally geodesic correspondence in every codimension.

\subsection{Radial graphs in warped products}
\label{subsec:warped-radial-graphs}

Let $I\subset(0,\infty)$ be an open interval. We identify
$I\times\Sn$ with the annular region $\{x\in\R^{n+1}:|x|\in I\}$
by $x=rz$, and consider
\begin{equation}
    \bar g
    =
    \epsilon\psi(r)^2\,dr^2+s(r)^2\,dz^2
    \quad\text{on }I\times\Sn,
    \label{eq:general-warped-metric}
\end{equation}
where $\epsilon\in\{1,-1\}$ and $\psi,s$ are positive smooth
functions. Thus $\bar g$ is Riemannian if $\epsilon=1$ and
Lorentzian if $\epsilon=-1$. In local coordinates $z^i$ on $\Sn$
we write $e_{ij}$ for the standard metric, $\widetilde\nabla$ for
its Levi--Civita connection and $\widetilde\Gamma^k_{ij}$ for its
Christoffel symbols. The following lemma is a direct computation.

\begin{lemma}
\label{lem:warped-christoffel}
The Christoffel symbols of \eqref{eq:general-warped-metric} that
may be nonzero are
\[
    \bar\Gamma^r_{rr}=\frac{\psi_r}{\psi},
    \qquad
    \bar\Gamma^j_{ri}=\bar\Gamma^j_{ir}=\frac{s_r}{s}\delta^j_i,
    \qquad
    \bar\Gamma^r_{ij}=-\frac{ss_r}{\epsilon\psi^2}e_{ij},
    \qquad
    \bar\Gamma^k_{ij}=\widetilde\Gamma^k_{ij}.
\]
\end{lemma}

A positive $C^2$ function $r$ on $\Sn$ with values in $I$ defines
the radial graph $X(z)=(r(z),z)$, that is, $X(z)=r(z)z$ in
Euclidean terms. Its tangent vectors are
\[
    X_i=r_i\,\partial_r+\partial_i,
    \qquad r_i:=\widetilde\nabla_ir,
\]
so its induced metric is
\[
    g_{ij}=s^2e_{ij}+\epsilon\psi^2r_ir_j.
\]
We write $r^i:=e^{ij}r_j$ and set
\begin{equation}
    \omega
    :=
    \sqrt{\psi^2+\epsilon\frac{\psi^4}{s^2}
        |\widetilde\nabla r|^2}.
    \label{eq:warped-omega}
\end{equation}

\begin{lemma}
\label{lem:warped-normal}
The vector field
\begin{equation}
    \nu
    =
    \frac1\omega
    \left(
        \epsilon\partial_r
        -
        \frac{\psi^2}{s^2}r^i\partial_i
    \right)
    \label{eq:warped-radial-normal}
\end{equation}
is normal to the graph and satisfies $\bar g(\nu,\nu)=\epsilon$.
When $\epsilon=-1$, the graph is spacelike if and only if
$\omega^2>0$, and then $\nu$ is timelike.
\end{lemma}

\begin{proof}
Put $V=\epsilon\partial_r-\frac{\psi^2}{s^2}r^i\partial_i$. Then
\[
    \bar g(V,X_j)
    =
    \epsilon\cdot\epsilon\psi^2r_j
    -
    \frac{\psi^2}{s^2}r^is^2e_{ij}
    =0,
    \qquad
    \bar g(V,V)
    =
    \epsilon\psi^2+\frac{\psi^4}{s^2}|\widetilde\nabla r|^2
    =
    \epsilon\omega^2.
\]
When $\epsilon=-1$, the graph is spacelike exactly when its normal
line is timelike, that is, when $\bar g(V,V)=-\omega^2<0$.
\end{proof}

For $\epsilon=1$ this is the outward normal. Its time orientation
in the de Sitter model is specified in
Section~\ref{subsec:spherical-radial-specialization}. We use the
convention
\[
    h(Y,Z):=\bar g(\bar D_Y\nu,Z)=-\bar g(\nu,\bar D_YZ)
\]
for the second fundamental form.

\begin{lemma}
\label{lem:warped-second-form}
The second fundamental form of the radial graph is
\begin{equation}
    h_{ij}
    =
    \frac1\omega
    \left(
        -\psi^2r_{ij}
        +\Bigl(2\frac{\psi^2s_r}{s}-\psi\psi_r\Bigr)r_ir_j
        +\epsilon ss_r\,e_{ij}
    \right),
    \qquad
    r_{ij}:=\widetilde\nabla_i\widetilde\nabla_jr.
    \label{eq:warped-second-form}
\end{equation}
\end{lemma}

\begin{proof}
Fix a point and choose normal coordinates for $e$ there, so that
$\widetilde\Gamma^k_{ij}=0$ at that point. By
Lemma~\ref{lem:warped-christoffel},
\[
    \bar D_{X_i}X_j
    =
    \Bigl(
        r_{ij}+\frac{\psi_r}{\psi}r_ir_j
        -\frac{ss_r}{\epsilon\psi^2}e_{ij}
    \Bigr)\partial_r
    +
    \frac{s_r}{s}\bigl(r_i\partial_j+r_j\partial_i\bigr).
\]
Since
$\bar g(\partial_r,\nu)=\psi^2/\omega$ and
$\bar g(\partial_k,\nu)=-\psi^2r_k/\omega$, we obtain
\[
    \bar g(\nu,\bar D_{X_i}X_j)
    =
    \frac{\psi^2}{\omega}
    \Bigl(
        r_{ij}+\frac{\psi_r}{\psi}r_ir_j
        -\frac{ss_r}{\epsilon\psi^2}e_{ij}
    \Bigr)
    -
    \frac{2\psi^2s_r}{\omega s}r_ir_j.
\]
Changing the sign and using $1/\epsilon=\epsilon$ gives
\eqref{eq:warped-second-form}.
\end{proof}

For the Euclidean metric, $\epsilon=1$, $\psi=1$ and $s=r$, so
$\omega=\sqrt{r^2+|\widetilde\nabla r|^2}/r$ and
\eqref{eq:warped-second-form} reduces to
\eqref{eq:euclidean-radial-second-form}.

\subsection{When are the two second fundamental forms proportional?}
\label{subsec:characterization}

Comparing \eqref{eq:warped-second-form} with
\eqref{eq:euclidean-radial-second-form}, we ask when the
two tensors differ only by a positive factor for every radial graph.

\begin{theorem}
\label{thm:characterization}
Let $n\geq2$, and let $\bar g$ be the warped product metric
\eqref{eq:general-warped-metric}. The following are equivalent.
\begin{enumerate}
    \item For every $C^2$ radial graph in $(I\times\Sn,\bar g)$,
    spacelike if $\epsilon=-1$, there is a positive function $\xi$
    on the graph such that
    \begin{equation}
        h^N_{ij}=\xi\,h^E_{ij}.
        \label{eq:proportional-second-forms}
    \end{equation}
    \item There are constants $\lambda>0$ and $\kappa\in\R$ such
    that $\epsilon+\kappa r^2>0$ on $I$ and
    \begin{equation}
        \psi=\frac{\sqrt\lambda}{\epsilon+\kappa r^2},
        \qquad
        s^2=\frac{\lambda r^2}{\epsilon+\kappa r^2}.
        \label{eq:characterized-warping}
    \end{equation}
\end{enumerate}
In this case
\begin{equation}
    \xi=\frac{\psi^2\sqrt{r^2+|\widetilde\nabla r|^2}}{r\omega},
    \label{eq:proportionality-factor}
\end{equation}
and in the dilated coordinate $\rho=\sqrt\lambda\,r$,
\[
    \bar g
    =
    \frac{\epsilon\,d\rho^2}{(\epsilon+\kappa'\rho^2)^2}
    +\frac{\rho^2\,dz^2}{\epsilon+\kappa'\rho^2},
    \qquad
    \kappa'=\frac{\kappa}{\lambda}.
\]
\end{theorem}

\begin{proof}
Write the bracket in \eqref{eq:warped-second-form} as
$Ar_{ij}+Br_ir_j+Ce_{ij}$, with
\[
    A=-\psi^2,
    \qquad
    B=2\frac{\psi^2s_r}{s}-\psi\psi_r,
    \qquad
    C=\epsilon ss_r.
\]
At a point, the value of $r$ and the first and second derivatives
of $r$ can be prescribed independently, with $r$ in $I$ and with
$\widetilde\nabla r$ small enough for spacelikeness. If
\eqref{eq:proportional-second-forms} holds for all graphs, take
first $\widetilde\nabla r=0$ and a Hessian $r_{ij}$ that is not a
multiple of $e_{ij}$; this is possible because $n\geq2$.
Proportionality of $Ar_{ij}+Ce_{ij}$ and $-rr_{ij}+r^2e_{ij}$ gives
$C=-rA$. Next take $r_{ij}=0$ and $\widetilde\nabla r\neq0$. Since
$r_ir_j$ and $e_{ij}$ are linearly independent for $n\geq2$,
proportionality of $Br_ir_j+Ce_{ij}$ and $2r_ir_j+r^2e_{ij}$ gives
$B=2C/r^2$. Thus
\begin{align}
    2\frac{\psi^2s_r}{s}-\psi\psi_r
    &=
    \frac{2\psi^2}{r},
    \label{eq:nec-1}\\
    \epsilon ss_r
    &=
    r\psi^2.
    \label{eq:nec-2}
\end{align}
Conversely, \eqref{eq:nec-1} and \eqref{eq:nec-2} make the bracket
equal to $\frac{\psi^2}{r}(-rr_{ij}+2r_ir_j+r^2e_{ij})$, and
\eqref{eq:proportional-second-forms} holds with the positive factor
\eqref{eq:proportionality-factor}.

It remains to solve \eqref{eq:nec-1}--\eqref{eq:nec-2}. Dividing
\eqref{eq:nec-1} by $\psi^2$ gives
\[
    \frac{d}{dr}\log\frac{s^2}{\psi}
    =
    \frac{d}{dr}\log r^2,
\]
so $s^2=\mu r^2\psi$ for a constant $\mu>0$. Substituting this
into \eqref{eq:nec-2}, written as $r\psi^2=\frac\epsilon2(s^2)_r$,
gives
\[
    r\psi^2=\frac{\epsilon\mu}{2}\bigl(2r\psi+r^2\psi_r\bigr).
\]
For $\varphi=1/\psi$ this is the linear equation
\[
    \varphi-\frac r2\varphi_r=\frac{\epsilon}{\mu},
\]
whose solutions are $\varphi=\epsilon/\mu+c\,r^2$ with $c$
constant. Setting $\kappa=\mu c$ and $\lambda=\mu^2$, we obtain
\eqref{eq:characterized-warping}; positivity of $\psi$ requires
$\epsilon+\kappa r^2>0$. Conversely, a direct substitution shows
that \eqref{eq:characterized-warping} satisfies
\eqref{eq:nec-1}--\eqref{eq:nec-2}.

Finally, for $r=a\rho$ with a constant $a>0$,
\[
    \frac{\epsilon\,dr^2}{(\epsilon+\kappa r^2)^2}
    +\frac{r^2\,dz^2}{\epsilon+\kappa r^2}
    =
    a^2\left(
    \frac{\epsilon\,d\rho^2}{(\epsilon+\kappa a^2\rho^2)^2}
    +\frac{\rho^2\,dz^2}{\epsilon+\kappa a^2\rho^2}
    \right).
\]
Taking $a=\lambda^{-1/2}$ proves the last assertion.
\end{proof}

\begin{remark}
For $n=1$ the three tensors $r_{ij}$, $r_ir_j$, $e_{ij}$ are
scalars, and the argument above does not apply. We assume $n\geq2$
whenever Theorem~\ref{thm:characterization} is used. The formulas
derived below for the models themselves hold for all $n\geq1$.
\end{remark}

\subsection{The space-form models}
\label{subsec:spherical-radial-specialization}

By Theorem~\ref{thm:characterization} we may normalize $\lambda=1$.
For $\kappa\in\R$ and $\epsilon\in\{1,-1\}$ define
\begin{equation}
    U_{\kappa,\epsilon}
    :=
    \{x\in\R^{n+1}:\epsilon+\kappa|x|^2>0\},
    \label{eq:projective-domain}
\end{equation}
and, for $r=|x|>0$ and $z=x/r\in\Sn$,
\begin{equation}
    \bar g
    =
    \frac{\epsilon}{(\epsilon+\kappa r^2)^2}\,dr^2
    +
    \frac{r^2}{\epsilon+\kappa r^2}\,dz^2.
    \label{eq:projective-polar-metric}
\end{equation}
This is \eqref{eq:general-warped-metric} with
\[
    \psi=\frac1{\epsilon+\kappa r^2},
    \qquad
    s=\frac r{\sqrt{\epsilon+\kappa r^2}}.
\]
Relative to the Euclidean metric, the radial eigenvalue of $\bar g$
is $\epsilon/(\epsilon+\kappa r^2)^2$ and each angular eigenvalue is $1/(\epsilon+\kappa r^2)$. Thus
$\epsilon=1$ gives a Riemannian metric and $\epsilon=-1$ gives a
Lorentzian one. In Cartesian coordinates,
\begin{equation}
    \bar g_x(Y,Z)
    =
    \frac{\langle Y,Z\rangle_E}{\epsilon+\kappa|x|^2}
    -
    \frac{\kappa
        \langle x,Y\rangle_E
        \langle x,Z\rangle_E}{(\epsilon+\kappa|x|^2)^2},
    \label{eq:projective-cartesian-metric}
\end{equation}
as one checks using $\langle x,dx\rangle_E=r\,dr$ and
$|dx|^2=dr^2+r^2dz^2$. When $\epsilon=1$ this expression extends
smoothly across $x=0$; the singularity of polar coordinates there
is only a coordinate singularity. We write $\N(\kappa,\epsilon)$
for $(U_{\kappa,\epsilon},\bar g)$ whenever
$U_{\kappa,\epsilon}\neq\emptyset$.

\begin{proposition}
\label{prop:models}
The metric \eqref{eq:projective-polar-metric} has constant sectional
curvature $\kappa$. For $a>0$ the models are as follows.
\begin{enumerate}
    \item If $(\kappa,\epsilon)=(0,1)$, then
    $\bar g$ is the Euclidean metric on $\R^{n+1}$.

    \item If $(\kappa,\epsilon)=(-a^2,1)$, then
    $0\leq r<a^{-1}$. The substitution
    $r=a^{-1}\tanh(a\rho)$ gives
    \[
        \bar g
        =
        d\rho^2+a^{-2}\sinh^2(a\rho)\,dz^2.
    \]
    This is hyperbolic space in Klein coordinates.

    \item If $(\kappa,\epsilon)=(a^2,1)$, then
    $0\leq r<\infty$. The substitution
    $r=a^{-1}\tan(a\rho)$, $0\leq\rho<\frac{\pi}{2a}$, gives
    \[
        \bar g
        =
        d\rho^2+a^{-2}\sin^2(a\rho)\,dz^2.
    \]
    This is an open spherical hemisphere in gnomonic
    coordinates.

    \item If $(\kappa,\epsilon)=(a^2,-1)$, then
    $a^{-1}<r<\infty$. The substitution
    $r=a^{-1}\coth(at)$, $t>0$, gives
    \[
        \bar g
        =
        -dt^2+a^{-2}\cosh^2(at)\,dz^2.
    \]
    This is the $t>0$ portion of de Sitter space in closed
    slicing.

    \item If $\epsilon=-1$ and $\kappa\leq0$, then
    $U_{\kappa,\epsilon}$ is empty.
\end{enumerate}
\end{proposition}

\begin{proof}
In case (2),
\[
    \epsilon+\kappa r^2=1-\tanh^2(a\rho)=\cosh^{-2}(a\rho),
    \qquad
    dr=\cosh^{-2}(a\rho)\,d\rho,
\]
so the radial term is $d\rho^2$ and
$r^2/(\epsilon+\kappa r^2)=a^{-2}\sinh^2(a\rho)$. Cases (3)
and (4) are the same computation with
$\epsilon+\kappa r^2=\cos^{-2}(a\rho)$ and
$\epsilon+\kappa r^2=\sinh^{-2}(at)$, respectively. The metrics
obtained are the standard constant curvature metrics. Case (5) is
immediate from $\epsilon+\kappa r^2=-1+\kappa r^2$.
Alternatively, the curvature can be computed directly from
Lemma~\ref{lem:warped-christoffel}; a coordinate-free computation
is given in Proposition~\ref{prop:projective-connection}.
\end{proof}

In the de Sitter model we choose $\partial_t$ to be future directed,
so that $-\partial_r$ is future directed. In this chart,
$r\to\infty$ corresponds to the limiting slice $t=0$, which is not
contained in the chart.

\begin{notation}
\label{nota:N}
Unless stated otherwise, $\N(\kappa,\epsilon)$ denotes one of the
models of Proposition~\ref{prop:models}, so that
$\operatorname{sgn}\epsilon+\operatorname{sgn}\kappa\geq0$.
\end{notation}

For comparison with the quadric models, give $\R\times\R^{n+1}$ the
coordinates $(T,Q)$ and the metric $-dT^2+|dQ|^2$, and let
$\mathbb H^{n+1}=\{-T^2+|Q|^2=-1,\ T>0\}$ and
$\mathbb S_d^{n+1}=\{-T^2+|Q|^2=1\}$. The maps
\[
    x\mapsto\frac{(1,x)}{\sqrt{1-|x|^2}}\quad(|x|<1),
    \qquad
    x\mapsto\frac{(1,x)}{\sqrt{|x|^2-1}}\quad(|x|>1)
\]
are isometries of $\N(-1,1)$ onto $\mathbb H^{n+1}$ and of $\N(1,-1)$
onto the $T>0$ part of $\mathbb S^{n+1}_d$, so that $x=Q/T$. In closed
slicing $T=\sinh t$, $Q=\cosh t\,z$ and $r=\coth t$; the ambient time
$T$ is distinct from the closed-slicing time, and the sphere $T=0$,
$|Q|=1$ is the limiting slice $t=0$. Nothing below depends on these
embeddings except the proof of Proposition~\ref{prop:crofton}.

\begin{remark}
\label{rem:no-ads}
The models do not contain anti-de Sitter or Minkowski space:
when $\epsilon=-1$, nonemptiness of $U_{\kappa,\epsilon}$ forces
$\kappa>0$. Geometrically, in a Lorentzian warped product
$-dt^2+s(t)^2dz^2$ over the unit sphere, a two-plane tangent to a
slice has sectional curvature $(1+\dot s^2)/s^2>0$. This restriction
disappears when the Euclidean inner product is replaced by a
Lorentzian one; see Remark~\ref{rem:general-bilinear-form}.
\end{remark}

\subsection{The comparison in terms of the Euclidean support function}
\label{subsec:second-fundamental-comparison}

The factor \eqref{eq:proportionality-factor} becomes particularly
simple when it is written using the Euclidean support value. This is
the observation that makes the rest of the paper possible: the
space-form geometry of a hypersurface is encoded in its Euclidean
support function.

\begin{proposition}
\label{prop:second-fundamental-comparison}
Let $M^n\subset\N(\kappa,\epsilon)$ be a $C^2$ hypersurface with
Euclidean unit normal $\mathbf n$, and assume
\[
    u(x):=\langle x,\mathbf n(x)\rangle_E>0.
\]
If $\epsilon=-1$, assume that $M$ is spacelike.
Then $\epsilon+\kappa u^2>0$, the normal
\eqref{eq:warped-radial-normal} is
\begin{equation}
    \nu
    =
    \frac{\sqrt{\epsilon+\kappa|x|^2}}{\sqrt{\epsilon+\kappa u^2}}
    \left(\mathbf n+\epsilon\kappa u\,x\right)
    \label{eq:projective-hypersurface-normal}
\end{equation}
in Euclidean terms, and
\begin{equation}
    h^N
    =
    \frac{1}{
        \sqrt{\epsilon+\kappa|x|^2}
        \sqrt{\epsilon+\kappa u^2}
    }\,h^E.
    \label{eq:positive-second-fundamental-comparison}
\end{equation}
When $\epsilon=-1$, the condition $\epsilon+\kappa u^2>0$ is
equivalent to spacelikeness.
\end{proposition}

\begin{proof}
Since $u>0$, the radial direction is transversal to $M$, so $M$ is
locally a radial graph $X(z)=r(z)z$ with Euclidean outward normal
$\mathbf n$. By \eqref{eq:euclidean-radial-normal},
\[
    u=\frac{r^2}{\sqrt{r^2+|\widetilde\nabla r|^2}},
    \qquad\text{so}\qquad
    r^2+|\widetilde\nabla r|^2=\frac{r^4}{u^2}
\]
and
\begin{equation}
    \epsilon r^2+\kappa r^4+\epsilon|\widetilde\nabla r|^2
    =\epsilon\bigl(r^2+|\widetilde\nabla r|^2\bigr)+\kappa r^4
    =\frac{r^4}{u^2}\bigl(\epsilon+\kappa u^2\bigr).
    \label{eq:radial-support-key}
\end{equation}
With $\psi=1/(\epsilon+\kappa r^2)$ and
$s=r/\sqrt{\epsilon+\kappa r^2}$, the quantity
\eqref{eq:warped-omega} becomes
\[
    \omega
    =
    \frac{\sqrt{\epsilon r^2+\kappa r^4+\epsilon|\widetilde\nabla r|^2}}
         {r(\epsilon+\kappa r^2)^{3/2}}
    =
    \frac{r\sqrt{\epsilon+\kappa u^2}}{u(\epsilon+\kappa r^2)^{3/2}}.
\]
For $\epsilon=-1$, Lemma~\ref{lem:warped-normal} and
\eqref{eq:radial-support-key} show that spacelikeness is equivalent
to $\epsilon+\kappa u^2>0$. For $\epsilon=1$, this is automatic if
$\kappa\geq0$, and follows from $u\leq r$ and $1+\kappa r^2>0$ if
$\kappa<0$.

The converse part of the proof of
Theorem~\ref{thm:characterization}, which is valid for every
$n\geq1$, gives $h^N=\xi h^E$ with
\[
    \xi
    =
    \frac{\psi^2\sqrt{r^2+|\widetilde\nabla r|^2}}{r\omega}
    =
    \frac1{(\epsilon+\kappa r^2)^2}\cdot\frac{r}{u}\cdot
    \frac{u(\epsilon+\kappa r^2)^{3/2}}{r\sqrt{\epsilon+\kappa u^2}}
    =
    \frac1{\sqrt{\epsilon+\kappa r^2}\sqrt{\epsilon+\kappa u^2}}.
\]
For the normal, write $\partial_r=z$ and $\partial_i=rz_i$ in
Euclidean terms, where $z_i=\partial_iz$. Then
$\widetilde\nabla r=r^iz_i$ and
$\mathbf n=(u/r^2)(rz-r^iz_i)$. Using
$1+\epsilon\kappa r^2=\epsilon(\epsilon+\kappa r^2)$, we find
\[
    \mathbf n+\epsilon\kappa u\,x
    =
    \frac{u(\epsilon+\kappa r^2)}{r}
    \left(
        \epsilon z-\frac{r^iz_i}{r(\epsilon+\kappa r^2)}
    \right)
    =
    \frac{u(\epsilon+\kappa r^2)\,\omega}{r}\,\nu.
\]
Inserting the value of $\omega$ gives
\eqref{eq:projective-hypersurface-normal}.
\end{proof}

\begin{remark}
For a Euclidean radial graph oriented by its Euclidean outward
normal, $u>0$. In the de Sitter case $\kappa=a^2$, the
spacelike condition is therefore exactly $u>a^{-1}$.
Moreover,
\[
    \left\langle\nu,\frac{x}{r}\right\rangle_E
    =
    -\frac{(\epsilon+\kappa r^2)^{3/2}u}{r\sqrt{\epsilon+\kappa u^2}}<0,
\]
so the normal in \eqref{eq:projective-hypersurface-normal}
is future directed for the time orientation fixed above.
This orientation is independent of which region bounded by
the hypersurface is later selected for volume calculations.
\end{remark}

Since the factor in \eqref{eq:positive-second-fundamental-comparison}
is positive, the two second fundamental forms vanish together and
have the same definiteness. We record the immediate consequences.

\begin{corollary}
\label{cor:hypersurface-convexity}
Let $M$ be as in Proposition~\ref{prop:second-fundamental-comparison}.
\begin{enumerate}
    \item $M$ is totally geodesic in $\N(\kappa,\epsilon)$ if and only
    if it is an open piece of an affine hyperplane.
    \item $M$ is (strictly) convex in $\N(\kappa,\epsilon)$ with
    respect to $\nu$ if and only if it is (strictly) convex in
    $\R^{n+1}$ with respect to $\mathbf n$.
    \item If $\epsilon=1$, a domain in $U_{\kappa,1}$ is convex for
    $\bar g$ if and only if it is Euclidean convex.
\end{enumerate}
\end{corollary}

The third statement uses that convex domains are described by
supporting hyperplanes, which by the first statement are the same
for both metrics. A proof that does not rely on hypersurfaces is
given in Corollary~\ref{cor:projective-geodesics-convexity}.

Note that the comparison concerns the bilinear second fundamental
forms. The shape operators are not scalar multiples of each other,
since the induced metrics are different.

\subsection{The Cartesian form and the projective connection}
\label{subsec:cartesian-form}

This subsection explains
Proposition~\ref{prop:second-fundamental-comparison} without
coordinates and extends the totally geodesic statement to every
codimension.

\begin{proposition}
\label{prop:projective-connection}
The Levi--Civita connection of
\eqref{eq:projective-cartesian-metric} on $U_{\kappa,\epsilon}$ is
\begin{equation}
    \bar D_YZ
    =D^0_YZ+\alpha(Y)Z+\alpha(Z)Y,
    \qquad
    \alpha=-\frac12\,d\log (\epsilon+\kappa|x|^2),
    \label{eq:projective-connection}
\end{equation}
where $D^0$ is the flat connection, and
$\bar R(Y,Z)T=\kappa\bigl(\bar g(Z,T)Y-\bar g(Y,T)Z\bigr)$.
\end{proposition}

\begin{proof}
With $\alpha_i=-\kappa x_i/(\epsilon+\kappa|x|^2)$, direct
differentiation of \eqref{eq:projective-cartesian-metric} gives
$\partial_k\bar g_{ij}
=2\alpha_k\bar g_{ij}+\alpha_i\bar g_{kj}
+\alpha_j\bar g_{ik}$, so the torsion-free connection
with $\bar\Gamma^k_{ij}=\alpha_i\delta^k_j
+\alpha_j\delta^k_i$ is metric. Since $d\alpha=0$,
substitution gives
$\bar R(\partial_i,\partial_j)\partial_k
=Q_{ik}\partial_j-Q_{jk}\partial_i$ with
$Q_{ij}=\partial_i\alpha_j-\alpha_i\alpha_j
=-\kappa\bar g_{ij}$.
\end{proof}

The correction term in \eqref{eq:projective-connection} is tangent to
any submanifold containing $Y$ and $Z$. For a hypersurface with
normal \eqref{eq:projective-hypersurface-normal} one checks that
$\bar g(\nu,T)=\xi\langle\mathbf n,T\rangle_E$ for every vector $T$,
with $\xi$ the factor in
\eqref{eq:positive-second-fundamental-comparison}. Hence
$h^N(Y,Z)=-\bar g(\nu,D^0_YZ)=\xi\,h^E(Y,Z)$ for tangent fields, which
is \eqref{eq:positive-second-fundamental-comparison} again. The same
tangency works in every codimension.

\begin{theorem}[Totally geodesic correspondence]
\label{thm:totally-geodesic-correspondence}
Let $M^m$, $1\leq m\leq n+1$, be a connected immersed submanifold of
$U_{\kappa,\epsilon}$ with nondegenerate induced metric. Then $M$ is
totally geodesic for $\bar g$ if and only if it is totally geodesic
for the Euclidean metric, if and only if its image is an open subset
of an affine $m$-plane.
\end{theorem}

\begin{proof}
By \eqref{eq:projective-connection}, $\bar D_YZ\in TM$ if and only if
$D^0_YZ\in TM$ for tangent fields $Y,Z$, which gives the first
equivalence by the Gauss formula. If $M$ is Euclidean totally
geodesic, a frame parallel for the induced connection is
$D^0$-parallel, so all tangent spaces equal a fixed $L=T_pM$ and the
image lies, as an open subset, in $p+L$. The converse is clear.
\end{proof}

\begin{corollary}
\label{cor:projective-geodesics}
\label{cor:projective-geodesics-convexity}
The unparameterized geodesics of $\bar g$, including null geodesics in
the Lorentzian case, are the pieces of straight lines in
$U_{\kappa,\epsilon}$. Consequently, for $\epsilon=1$ a subset of
$U_{\kappa,1}$ is geodesically convex if and only if it is Euclidean
convex.
\end{corollary}

\begin{proof}
For a regular curve,
$\bar D_{\dot x}\dot x=\ddot x+2\alpha(\dot x)\dot x$, which is
parallel to $\dot x$ exactly when $\ddot x$ is. For $\epsilon=1$ the
domain $U_{\kappa,1}$ is a Euclidean ball or $\R^{n+1}$, so the
geodesic segment joining two of its points is the Euclidean one.
\end{proof}

\begin{remark}
\label{rem:beltrami}
Corollary~\ref{cor:projective-geodesics} is the easy direction of
Beltrami's theorem~\cite{Beltrami1865}: a metric on a domain of
$\R^{n+1}$ whose unparameterized geodesics are straight lines has
constant curvature, and in suitable affine coordinates it is one of
the metrics \eqref{eq:projective-cartesian-metric}. Similarly, for
$\epsilon=1$, Cartan's axiom of planes~\cite{Cartan1946} shows that
a Riemannian metric for which affine hyperplanes are totally
geodesic has constant curvature. The hypothesis of
Theorem~\ref{thm:characterization}, proportionality of the second
fundamental forms of all radial graphs, in particular forces affine
hyperplanes to be totally geodesic, and the theorem restricts the
metric to the warped product class from the outset. Its point is not
a weaker hypothesis but an elementary proof that also covers the
Lorentzian case and yields the explicit factor
\eqref{eq:proportionality-factor}, which is what the duality uses.
\end{remark}

\begin{remark}
\label{rem:general-bilinear-form}
Proposition~\ref{prop:projective-connection} and
Theorem~\ref{thm:totally-geodesic-correspondence} remain valid when
$\langle\cdot,\cdot\rangle_E$ in \eqref{eq:projective-cartesian-metric}
is replaced by a constant nondegenerate symmetric bilinear form $b$ and
$\epsilon+\kappa|x|^2$ by $1+\kappa b(x,x)$. For Lorentzian $b$ this
gives projective charts of $\R^{n,1}$, $\mathbb S^{n+1}_d$ and
$\operatorname{AdS}^{n+1}$ for $\kappa=0$, $\kappa>0$, $\kappa<0$, and
$h^N=h^E/\sqrt{|\chi|}$ with $\chi=\bar g^{-1}(\ell,\ell)$,
$\ell=\langle\mathbf n,\cdot\rangle_E$. Minkowski and anti-de Sitter
space are thus excluded from this paper only because they lack the
spherical radial structure used for polarity, not because the
projective correspondence fails.
\end{remark}

\section{Hypersurfaces in
\texorpdfstring{\( \mathbb N(\kappa,\epsilon ) \)}{space forms} through Euclidean data}
\label{sec:conformal-support}

We introduce the radial conformal field and its associated
support function. We first work in a semi-Riemannian warped
product and then specialize to the spherical radial models
$\N(\kappa,\epsilon)$. Throughout, hypersurfaces are assumed
to be spacelike when the ambient metric is Lorentzian.

\subsection{The radial conformal field}
\label{subsec:radial-conformal-field}

Let $\bar g=\epsilon\psi^2dr^2+s^2dz^2$ be the warped product
metric \eqref{eq:general-warped-metric} of
Section~\ref{subsec:warped-radial-graphs}. Define
\begin{equation}
    W:=\frac{s}{\psi}\partial_r,
    \qquad
    \zeta:=\epsilon\frac{s_r}{\psi}.
    \label{eq:warped-conformal-field}
\end{equation}
Choose a potential $\Phi=\Phi(r)$ satisfying
\begin{equation}
    \Phi_r=\epsilon s\psi.
    \label{eq:warped-conformal-potential}
\end{equation}
The additive constant in $\Phi$ will play no role.

\begin{proposition}
\label{prop:radial-conformal-field}
The vector field $W$ is the ambient gradient of $\Phi$ and
satisfies
\begin{equation}
    \bar D_YW=\epsilon\zeta Y
    \label{eq:closed-conformal-field}
\end{equation}
for every ambient vector field $Y$. Consequently,
\begin{equation}
    \bar\nabla^2\Phi=\epsilon\zeta\bar g,
    \qquad
    \mathcal L_W\bar g=2\epsilon\zeta\bar g.
    \label{eq:conformal-hessian-lie}
\end{equation}
\end{proposition}

\begin{proof}
By \eqref{eq:warped-conformal-potential},
\[
    \bar\nabla\Phi
    =
    \frac{\Phi_r}{\epsilon\psi^2}\partial_r
    =
    \frac{s}{\psi}\partial_r
    =
    W.
\]
The warped-product connection satisfies
\[
    \bar D_{\partial_r}\partial_r
    =
    \frac{\psi_r}{\psi}\partial_r,
    \qquad
    \bar D_{\partial_i}\partial_r
    =
    \frac{s_r}{s}\partial_i,
\]
where $\partial_i$ is tangent to the spherical factor.
It follows that
\[
    \bar D_{\partial_r}W
    =
    \frac{s_r}{\psi}\partial_r,
    \qquad
    \bar D_{\partial_i}W
    =
    \frac{s_r}{\psi}\partial_i.
\]
Since $s_r/\psi=\epsilon\zeta$, this proves
\eqref{eq:closed-conformal-field}. The remaining identities
follow by taking inner products and symmetrizing.
\end{proof}

\subsection{The generalized support function}
\label{subsec:generalized-support}

Let $M$ be an oriented hypersurface with positive definite
induced metric $g$. Choose a unit normal $\nu$ satisfying
\[
    \bar g(\nu,\nu)=\epsilon,
\]
and use the second fundamental form convention
\[
    h(Y,Z):=\bar g(\bar D_Y\nu,Z).
\]
The shape operator is denoted by $\mathcal W$, so that
\[
    h(Y,Z)=g(\mathcal W Y,Z).
\]
Define the generalized support function by
\begin{equation}
    \bar u:=\bar g(W,\nu).
    \label{eq:generalized-support-definition}
\end{equation}
We use the same notation $\Phi$ for the restriction of the
ambient potential to $M$, and write $\nabla$ for the
Levi--Civita connection of $g$.
For a radial graph $X(z)=(r(z),z)$ we use the normal
\eqref{eq:warped-radial-normal} of Lemma~\ref{lem:warped-normal}.
Since $\bar g(\partial_r,\nu)=\psi^2/\omega$, its generalized
support function is
\begin{equation}
    \bar u
    =
    \bar g(W,\nu)
    =
    \frac{s}{\psi}\cdot\frac{\psi^2}{\omega}
    =
    \frac{s\psi}{\omega}>0.
    \label{eq:warped-radial-support}
\end{equation}
This choice agrees with the Euclidean outward orientation
when $\epsilon=1$. Its time orientation in the de Sitter
model is specified below.

\subsection{Specialization to the space-form models}
\label{subsec:spaceform-conformal-support}

For $\N(\kappa,\epsilon)$, the spherical radial metric has
\[
    \psi=\frac1{\epsilon+\kappa r^2},
    \qquad
    s=\frac r{\sqrt{\epsilon+\kappa r^2}}.
\]
Since
\[
    s_r=\frac{\epsilon}{(\epsilon+\kappa r^2)^{3/2}},
\]
the preceding definitions become
\begin{equation}
    W=r\sqrt{\epsilon+\kappa r^2}\,\partial_r,
    \qquad
    \Phi_r=\frac{\epsilon r}{(\epsilon+\kappa r^2)^{3/2}},
    \qquad
    \zeta=\frac1{\sqrt{\epsilon+\kappa r^2}}.
    \label{eq:spaceform-conformal-data}
\end{equation}
In particular, $\zeta>0$ in every model under consideration.
When $\kappa\neq0$, one may choose
\[
    \Phi=-\frac{\epsilon}{\kappa\sqrt{\epsilon+\kappa r^2}}.
\]
In the Euclidean case $(\kappa,\epsilon)=(0,1)$, one may
choose $\Phi=r^2/2$.
For a radial graph in $\N(\kappa,\epsilon)$, formula
\eqref{eq:warped-radial-support} gives
\begin{equation}
    \bar u
    =
    \frac{r^2}{
        \sqrt{
            \epsilon r^2+\kappa r^4
            +\epsilon|\widetilde\nabla r|^2
        }
    }.
    \label{eq:spaceform-radial-support}
\end{equation}
When $\epsilon=-1$, positivity of the expression under
the square root is exactly the spacelike condition.
For the de Sitter branch described in
Section~\ref{sec:projective-coordinates},
the normal \eqref{eq:warped-radial-normal} is future directed.

The generalized support function also has a simple
expression in terms of the Euclidean support value.

\begin{proposition}
\label{prop:generalized-euclidean-support}
Let $M$ be a Euclidean radial graph in
$\N(\kappa,\epsilon)$, with Euclidean outward unit normal
$\mathbf n$, and put
\[
    u:=\langle X,\mathbf n\rangle_E>0.
\]
Assume that $M$ is spacelike when $\epsilon=-1$.
Then
\begin{equation}
    \bar u
    =
    \frac{u}{\sqrt{\epsilon+\kappa u^2}}.
    \label{eq:generalized-support-in-euclidean-support}
\end{equation}
If $M$ is the boundary of a Euclidean body of class $C^2_+$
containing the origin, its normal parametrization gives
\begin{equation}
    \zeta(y)
    =
    \frac1{
        \sqrt{
            \epsilon+\kappa
            \bigl(u(y)^2+|\widetilde\nabla u(y)|^2\bigr)
        }
    }.
    \label{eq:zeta-in-euclidean-support}
\end{equation}
\end{proposition}

\begin{proof}
By \eqref{eq:radial-support-key}, substitution into
\eqref{eq:spaceform-radial-support} proves the first assertion.

For the second, use
\[
    |X(y)|^2=u(y)^2+|\widetilde\nabla u(y)|^2
\]
in $\zeta=(\epsilon+\kappa|X|^2)^{-1/2}$.
\end{proof}


\subsection{Conventions for hypersurfaces}
\label{sec:spaceform-parametrizations}

At a point $X$ the ambient metric is
\eqref{eq:projective-cartesian-metric}.
When $\epsilon=-1$, all hypersurfaces considered below
are assumed to be spacelike.

We use $g$, $h$, and $\mathcal W$ for the induced metric,
second fundamental form, and shape operator in
$\N(\kappa,\epsilon)$. Their Euclidean counterparts carry
the superscript $E$. Our conventions are
\[
    h(Y,Z)=\bar g(\bar D_Y\nu,Z),
    \qquad
    \mathcal W^i{}_j=g^{ik}h_{kj}.
\]
Whenever $h$ is invertible, $h^{ij}$ denotes its matrix
inverse, so that
\[
    (\mathcal W^{-1})^i{}_j=h^{ik}g_{kj}.
\]

\subsection{Radial parametrization}
\label{subsec:spaceform-radial-parametrization}

Let
\[
    X(z)=r(z)z,
    \qquad z\in\Sn,
\]
be a positive $C^2$ Euclidean radial graph whose image
lies in $\N(\kappa,\epsilon)$. Thus $\epsilon+\kappa r^2>0$.
When $\epsilon=-1$, spacelikeness is equivalent to
\begin{equation}
    \epsilon r^2+\kappa r^4+\epsilon|\widetilde\nabla r|^2>0.
    \label{eq:radial-spacelike-condition}
\end{equation}
For $\epsilon=1$, this inequality holds automatically.

We use local coordinates $z^i$ on $\Sn$, with metric
$e_{ij}$, and write
\[
    r_i=\widetilde\nabla_i r,
    \qquad
    r_{ij}=\widetilde\nabla_i\widetilde\nabla_j r,
    \qquad
    r^i=e^{ij}r_j.
\]

\begin{proposition}[Radial parametrization]
\label{prop:spaceform-radial-parametrization}
The unit normal compatible with the positive comparison
of second fundamental forms is
\begin{equation}
    \nu
    =
    \frac{r(\epsilon+\kappa r^2)^{3/2}}
    {\sqrt{\epsilon r^2+\kappa r^4+\epsilon|\widetilde\nabla r|^2}}
    \left(
        \epsilon\partial_r
        -
        \frac{r^i}{r^2(\epsilon+\kappa r^2)}\partial_i
    \right).
    \label{eq:spaceform-radial-normal}
\end{equation}
The induced metric and its inverse are
\begin{align}
    g_{ij}
    &=
    \frac{r^2}{\epsilon+\kappa r^2}e_{ij}
    +
    \frac{\epsilon}{(\epsilon+\kappa r^2)^2}r_ir_j,
    \label{eq:spaceform-radial-metric}\\
    g^{ij}
    &=
    \frac{\epsilon+\kappa r^2}{r^2}
    \left(
        e^{ij}
        -
        \frac{\epsilon r^ir^j}
        {\epsilon r^2+\kappa r^4+\epsilon|\widetilde\nabla r|^2}
    \right).
    \label{eq:spaceform-radial-inverse-metric}
\end{align}
The second fundamental form is
\begin{equation}
    h_{ij}
    =
    \frac{
        -rr_{ij}+2r_ir_j+r^2e_{ij}
    }{
        \sqrt{\epsilon+\kappa r^2}
        \sqrt{\epsilon r^2+\kappa r^4+\epsilon|\widetilde\nabla r|^2}
    },
    \label{eq:spaceform-radial-second-form}
\end{equation}
and the shape operator is
\begin{equation}
\begin{split}
    \mathcal W^i{}_j
    &=
    \frac{\sqrt{\epsilon+\kappa r^2}}{
        r^2\sqrt{\epsilon r^2+\kappa r^4+\epsilon|\widetilde\nabla r|^2}
    }
    \left(
        e^{ik}
        -
        \frac{\epsilon r^ir^k}
        {\epsilon r^2+\kappa r^4+\epsilon|\widetilde\nabla r|^2}
    \right)\\
    &\qquad\qquad\times
    \left(
        -rr_{kj}+2r_kr_j+r^2e_{kj}
    \right).
\end{split}
    \label{eq:spaceform-radial-shape}
\end{equation}
The area element is
\begin{equation}
    \dmu_g
    =
    \frac{
        r^{n-1}
        \sqrt{\epsilon r^2+\kappa r^4+\epsilon|\widetilde\nabla r|^2}
    }{(\epsilon+\kappa r^2)^{(n+1)/2}}
    \,d\mu_e.
    \label{eq:spaceform-radial-area}
\end{equation}
Here $d\mu_e$ is the standard area element of $\Sn$.
\end{proposition}

\begin{proof}
The normal is \eqref{eq:warped-radial-normal} with the values of
$\psi$ and $s$ of $\N(\kappa,\epsilon)$, the metric follows from
\eqref{eq:projective-polar-metric} and $X_i=r_i\partial_r+\partial_i$,
and its inverse is verified by multiplication. By
\eqref{eq:radial-support-key},
$\epsilon+\kappa u^2
=(\epsilon r^2+\kappa r^4+\epsilon|\widetilde\nabla r|^2)
/(r^2+|\widetilde\nabla r|^2)$, so
\eqref{eq:positive-second-fundamental-comparison} and
\eqref{eq:euclidean-radial-second-form} give
\eqref{eq:spaceform-radial-second-form}; contracting with $g^{ik}$
gives the shape operator. Finally,
$\det(g_{ij})/\det(e_{ij})
=\bigl(r^2/(\epsilon+\kappa r^2)\bigr)^n
\bigl(1+\epsilon|\widetilde\nabla r|^2/(r^2(\epsilon+\kappa r^2))\bigr)$,
which gives \eqref{eq:spaceform-radial-area}.
\end{proof}

Along the graph, $\bar u$ and $\zeta$ are given by
\eqref{eq:spaceform-radial-support} and
\eqref{eq:spaceform-conformal-data}.

\begin{remark}
\label{rem:coordinate-spheres}
For a coordinate sphere $r=r_0$, the preceding formulas
give
\[
    g_{ij}=\frac{r_0^2}{\epsilon+\kappa r_0^2}e_{ij},
    \qquad
    h_{ij}=\frac{r_0}{\epsilon+\kappa r_0^2}e_{ij},
    \qquad
    \mathcal W^i{}_j=\frac1{r_0}\delta^i_j.
\]
Thus every principal curvature is $1/r_0$ for the chosen
normal, in both the Riemannian and de Sitter models.
These coordinate spheres are totally umbilical.
\end{remark}

\subsection{Euclidean normal parametrization}
\label{subsec:spaceform-normal-parametrization}

Let $\Omega\in\mathcal K_o^{n+1}$ be of class $C^2_+$,
and assume that $M=\partial\Omega$ lies in
$\N(\kappa,\epsilon)$. In the de Sitter case, we require
only the boundary $M$, rather than the entire Euclidean
body $\Omega$, to lie in the coordinate domain.

Let $u$ be the Euclidean support function of $\Omega$.
The Euclidean normal parametrization is
\[
    X(y)=u(y)y+\widetilde\nabla u(y),
    \qquad y\in\Sn.
\]
Since $|X|^2=u^2+|\widetilde\nabla u|^2$, the coordinate-domain
condition is
\[
    \epsilon+\kappa u^2+\kappa|\widetilde\nabla u|^2>0.
\]
When $\epsilon=-1$, the spacelike condition is
$\epsilon+\kappa u^2>0$ by
Proposition~\ref{prop:second-fundamental-comparison}.
For $\epsilon=1$, it follows from the previous inequality.

We use local coordinates $y^a$ on $\Sn$ and retain the
notation
\[
    h^E_{ab}=u_{ab}+ue_{ab},
    \qquad
    u^a=e^{ab}u_b.
\]
The tensor $h^E$ is positive definite.

\begin{proposition}[Metric and second fundamental form]
\label{prop:normal-metric-second-form}
In Euclidean normal coordinates, the induced metric is
\begin{equation}
    g_{ab}
    =
    \frac1{\epsilon+\kappa u^2+\kappa|\widetilde\nabla u|^2}
    \left(
        e^{cd}-\frac{\kappa u^cu^d}{\epsilon+\kappa u^2+\kappa|\widetilde\nabla u|^2}
    \right)
    h^E_{ac}h^E_{bd},
    \label{eq:spaceform-normal-metric}
\end{equation}
and its inverse is
\begin{equation}
    g^{ab}
    =
    (\epsilon+\kappa u^2+\kappa|\widetilde\nabla u|^2)\,(h^E)^{ac}
    \left(
        e_{cd}+\frac{\kappa u_cu_d}{\epsilon+\kappa u^2}
    \right)
    (h^E)^{db}.
    \label{eq:spaceform-normal-inverse-metric}
\end{equation}
The second fundamental form and its inverse are
\begin{equation}
\begin{gathered}
    h_{ab}
    =
    \frac{h^E_{ab}}{\sqrt{\epsilon+\kappa u^2}\sqrt{\epsilon+\kappa u^2+\kappa|\widetilde\nabla u|^2}},
    \\
    h^{ab}
    =
    \sqrt{\epsilon+\kappa u^2}\sqrt{\epsilon+\kappa u^2+\kappa|\widetilde\nabla u|^2}\,(h^E)^{ab}.
\end{gathered}
    \label{eq:spaceform-normal-second-form}
\end{equation}
\end{proposition}

\begin{proof}
The Euclidean normal parametrization satisfies
\[
    X_a=h^E_{ab}e^{bc}y_c.
\]
Consequently,
\[
    \langle X_a,X_b\rangle_E
    =
    e^{cd}h^E_{ac}h^E_{bd},
    \qquad
    \langle X,X_a\rangle_E=h^E_{ac}u^c.
\]
Substituting these identities into
\eqref{eq:projective-cartesian-metric}
gives \eqref{eq:spaceform-normal-metric}.

Since the two denominators below differ by
$\kappa|\widetilde\nabla u|^2$, the matrices
\[
    e^{ab}-\frac{\kappa u^au^b}{\epsilon+\kappa u^2+\kappa|\widetilde\nabla u|^2}
    \quad\text{and}\quad
    e_{ab}+\frac{\kappa u_au_b}{\epsilon+\kappa u^2}
\]
are inverses. This proves
\eqref{eq:spaceform-normal-inverse-metric}.

The second fundamental form follows from
\eqref{eq:positive-second-fundamental-comparison},
and its inverse follows by matrix inversion.
\end{proof}

\begin{proposition}[Shape operator and its inverse]
\label{prop:normal-shape-operator}
The shape operator in Euclidean normal coordinates is
\begin{equation}
    \mathcal W^a{}_b
    =
    \frac{\sqrt{\epsilon+\kappa u^2+\kappa|\widetilde\nabla u|^2}}{\sqrt{\epsilon+\kappa u^2}}
    (h^E)^{ac}
    \left(
        e_{cb}+\frac{\kappa u_cu_b}{\epsilon+\kappa u^2}
    \right).
    \label{eq:spaceform-normal-shape}
\end{equation}
Its inverse is
\begin{equation}
    (\mathcal W^{-1})^a{}_b
    =
    \frac{\sqrt{\epsilon+\kappa u^2}}{\sqrt{\epsilon+\kappa u^2+\kappa|\widetilde\nabla u|^2}}
    \left(
        e^{ac}-\frac{\kappa u^au^c}{\epsilon+\kappa u^2+\kappa|\widetilde\nabla u|^2}
    \right)
    (u_{cb}+ue_{cb}).
    \label{eq:spaceform-normal-inverse-shape}
\end{equation}
\end{proposition}

\begin{proof}
Contracting \eqref{eq:spaceform-normal-inverse-metric}
with $h_{cb}$ gives
\[
    \mathcal W^a{}_b=g^{ac}h_{cb},
\]
which is \eqref{eq:spaceform-normal-shape}.
Similarly,
\[
    (\mathcal W^{-1})^a{}_b=h^{ac}g_{cb}
\]
gives \eqref{eq:spaceform-normal-inverse-shape}.
\end{proof}

By Proposition~\ref{prop:generalized-euclidean-support},
$\bar u=u/\sqrt{\epsilon+\kappa u^2}$ and
$\zeta=(\epsilon+\kappa u^2+\kappa|\widetilde\nabla u|^2)^{-1/2}$.
Thus the immersion, induced metric, second fundamental form, shape
operator, generalized support function and conformal factor are all
determined by the Euclidean support function $u$.

\begin{remark}
The formula for $\mathcal W^{-1}$ is particularly useful
for duality: it is linear in the Euclidean curvature-radius
tensor $u_{ab}+ue_{ab}$, while its remaining coefficients
depend only on $u$ and $\widetilde\nabla u$.
The substitution $\widehat r=1/u$ will convert this
expression into a radial shape-operator formula in the
dual model.
\end{remark}

\section{Polar duality}
\label{sec:spaceform-duality}

We now derive the classical dualities (see the introduction for
references) in a uniform way from Euclidean polarity in the charts
$\N(\kappa,\epsilon)$, keeping track of the lower order quantities
that enter curvature equations. By Section~\ref{sec:conformal-support},
the geometry of $M$ in the normal parametrization and that of its
polar in the radial parametrization are given by the same formulas
once $\kappa$ and $\epsilon$ are interchanged.

Throughout this section, the curvature is normalized by
\[
    \kappa\in\{1,-1\},
    \qquad
    \epsilon\in\{1,-1\},
    \qquad
    \kappa+\epsilon\geq0.
\]
Other nonzero curvatures can be treated in the same way.

\begin{definition}
\label{def:dual-parameters}
The \emph{dual parameters} are
\begin{equation}
    \widehat\kappa:=\epsilon,
    \qquad
    \widehat\epsilon:=\kappa,
    \label{eq:dual-parameters}
\end{equation}
and we call $\N(\kappa,\epsilon)$ and
$\N(\widehat\kappa,\widehat\epsilon)$ dual to each other. In words:
the curvature of the dual space is the signature of the original
space, and the signature of the dual space is the curvature of the
original space.
\end{definition}

The corresponding pairs are
\[
\begin{array}{c|c}
    \text{original model}
    & \text{dual model}\\ \hline
    \N(-1,1)=\mathbb H^{n+1}
    & \N(1,-1)=\mathbb S^{n+1}_d\\
    \N(1,-1)=\mathbb S^{n+1}_d
    & \N(-1,1)=\mathbb H^{n+1}\\
    \N(1,1)=\mathbb S^{n+1}_+
    & \N(1,1)=\mathbb S^{n+1}_+
\end{array}
\]
Euclidean space is not included: the exchange would produce the
signature parameter $0$. Correspondingly, there is no reciprocal
duality of principal curvatures for Euclidean hypersurfaces in this
setting.

\subsection{Admissibility of the polar hypersurface}
\label{subsec:dual-admissibility}

Let $\Omega\in\mathcal K_o^{n+1}$ be of class $C^2_+$ with
$M:=\partial\Omega\subset\N(\kappa,\epsilon)$, spacelike if
$\epsilon=-1$, and put $\widehat M:=\partial\Omega^*$. With $u$ the
Euclidean support function of $\Omega$, in Euclidean normal coordinates
\[
    X(y)=u(y)y+\widetilde\nabla u(y),
    \qquad
    \widehat X(y)=\frac{y}{u(y)},
\]
so $y$ is the normal parameter for $M$ and the radial parameter for
$\widehat M$.

\begin{proposition}
\label{prop:dual-admissibility}
The polar hypersurface $\widehat M$ lies in
$\N(\widehat\kappa,\widehat\epsilon)$, and is spacelike if
$\widehat\epsilon=-1$. With the normals fixed by the positive
comparison with Euclidean second fundamental forms, both $M$ and
$\widehat M$ have positive definite second fundamental forms. The polar
correspondence $P:M\to\widehat M$, $P(X(y))=\widehat X(y)$, is a $C^1$
diffeomorphism whose inverse is the polar correspondence for
$\Omega^*$.
\end{proposition}

\begin{proof}
The assumptions on $M$ give $\epsilon+\kappa u^2>0$ and
$\epsilon+\kappa u^2+\kappa|\widetilde\nabla u|^2>0$. Since
$\widehat r=1/u$,
\begin{align}
    \widehat\epsilon+\widehat\kappa\widehat r^2
    &=\frac{\epsilon+\kappa u^2}{u^2}>0,
    \label{eq:dual-domain-identity}\\
    \widehat r^2\bigl(\widehat\epsilon+\widehat\kappa\widehat r^2\bigr)
    +\widehat\epsilon|\widetilde\nabla\widehat r|^2
    &=\frac{\epsilon+\kappa u^2+\kappa|\widetilde\nabla u|^2}{u^4}>0.
    \label{eq:dual-spacelike-identity}
\end{align}
The first inequality says that $\widehat M$ lies in the dual coordinate
domain; the second is the spacelike condition when the dual model is
Lorentzian. Since the Euclidean polar of a body of class $C^2_+$ is
again of class $C^2_+$, the positive comparison of second fundamental
forms gives positive definite second fundamental forms in both
space-form metrics. The statements about $P$ follow from
Proposition~\ref{prop:euclidean-polar-correspondence}.
\end{proof}

\begin{remark}
In the hyperbolic case, $\Omega$ is compactly contained
in the Euclidean unit ball. Its polar $\Omega^*$ contains
the closed unit ball in its interior, so
$\partial\Omega^*$ lies in the de Sitter exterior chart.
Conversely, for an admissible de Sitter hypersurface,
the condition $u>1$ implies that $\Omega$ contains the
closed unit ball in its interior; its polar is therefore
compactly contained in the hyperbolic unit ball.

For a hyperbolic--de Sitter polar pair, we select
$\operatorname{int}\Omega$ as the hyperbolic region and
$\R^{n+1}\setminus\Omega^*$ as the de Sitter region.
The latter lies entirely in the de Sitter coordinate
domain and has boundary $\partial\Omega^*$.
These choices will be used in the enclosed-volume
formulas below.
\end{remark}

\begin{figure}[tbp]
    \centering
    \begin{tikzpicture}[scale=1.0]
      \fill[blue!50] (-4,-2.4) rectangle (4,2.4);
      \fill[blue!15] (0,0) ellipse (3 and 1.5);
      \draw[cyan!80!black,thick] (0,0) ellipse (3 and 1.5);
      \fill[teal!25] (0,0) circle (1);
      \draw[red,dashed,thick] (0,0) circle (1);
      \fill[green!70!black,fill opacity=0.8] (0,0) ellipse (0.3333 and 0.6667);
      \draw[thick] (0,0) ellipse (0.3333 and 0.6667);
      \draw (-0.55,0.45) -- (-1.45,0.95) node[left] {\small $\mathbb H^{n+1}$};
      \node at (2.55,1.55) {\small $\mathbb S^{n+1}_d$};
    \end{tikzpicture}
    \caption{A planar illustration of hyperbolic--de Sitter duality
    through Euclidean polarity. The black and cyan ellipses, with
    semiaxes $(1/3,2/3)$ and $(3,3/2)$, are polar boundaries; the
    green interior and dark blue exterior are the selected regions.
    The dashed circle is the ideal boundary $|x|=1$.}
    \label{fig:hyperbolic-desitter-polarity}
\end{figure}
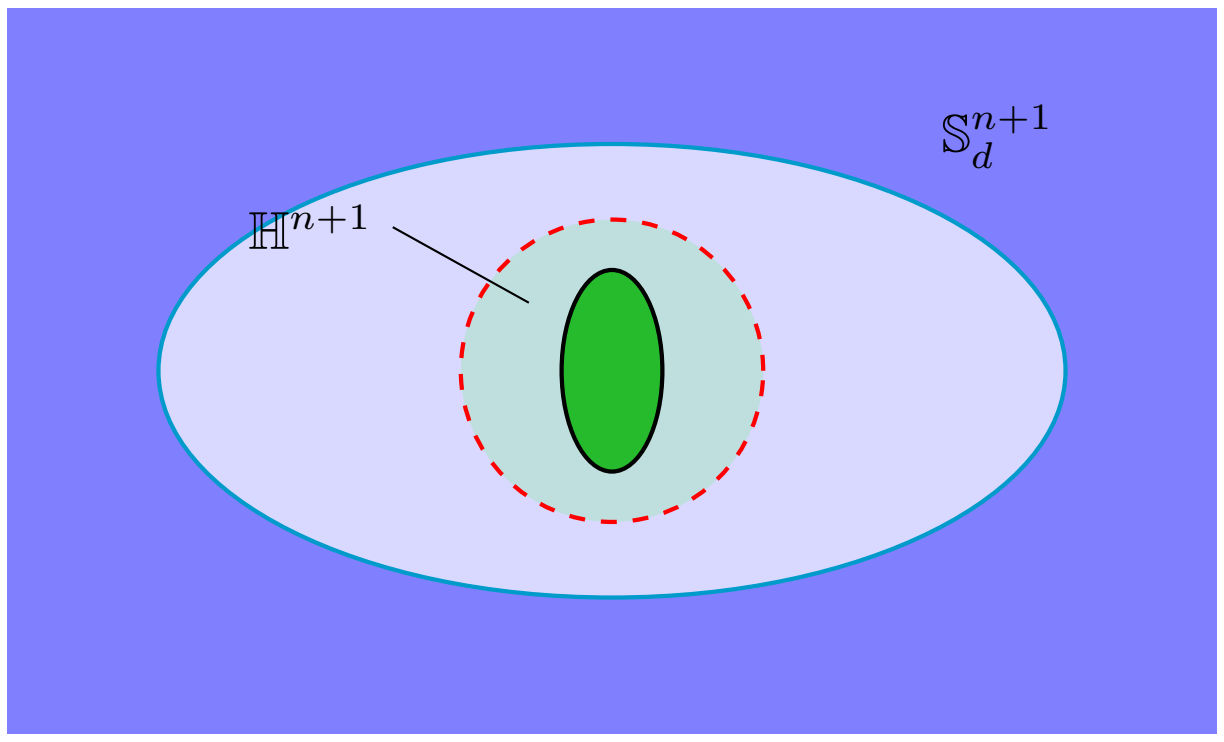

Figure~\ref{fig:hyperbolic-desitter-polarity} illustrates this: a
convex body in $\mathbb H^{n+1}$ is dual to the \emph{complement} of a
convex body in the de Sitter chart, and the two boundaries approach the
ideal boundary $|x|=1$ from opposite sides. A coordinate sphere of
radius $r<1$ in $\mathbb H^{n+1}$ is dual to the coordinate sphere of
radius $1/r$, which tends to the limiting slice $t=0$ as $r\to0$.
Corresponding points $x$ and
$\widehat x=\mathbf n(x)/u_\Omega(\mathbf n(x))$ need not lie on the
same radial ray. In the spherical case both charts represent
$\mathbb S^{n+1}_+$ on all of $\R^{n+1}$, and there is no separating
sphere.

\subsection{The fundamental forms under polarity}
\label{subsec:basic-computation}
\label{subsec:dual-fundamental-forms}

Let $g,h,\mathcal W$ denote the induced metric, second fundamental
form and shape operator of $M$, and $\widehat g,\widehat
h,\widehat{\mathcal W}$ those of $\widehat M$. We compare them in the
common parameter $y\in\Sn$, which is the Euclidean normal parameter of
$M$ and the Euclidean radial parameter of $\widehat M$. For an
endomorphism of $T\widehat M$ the pullback is
$P^*\widehat{\mathcal W}:=(dP)^{-1}\circ\widehat{\mathcal W}\circ dP$.

\begin{theorem}[Duality of fundamental forms]
\label{thm:dual-fundamental-forms}
\label{thm:inverse-weingarten-dual}
Under the polar correspondence,
\begin{equation}
    P^*\widehat h=h,
    \qquad
    (P^*\widehat g)(Y,Z)=g(\mathcal W Y,\mathcal W Z),
    \qquad
    P^*\widehat{\mathcal W}=\mathcal W^{-1}.
    \label{eq:dual-second-form}
\end{equation}
In particular, the principal curvatures at corresponding points are
reciprocal: $\widehat\lambda_i(\widehat x)=1/\lambda_i(x)$ for
matched eigendirections.
\end{theorem}

\begin{proof}
Write $h^E_{ab}=u_{ab}+ue_{ab}$ and $D:=\epsilon+\kappa u^2$,
$D_1:=\epsilon+\kappa u^2+\kappa|\widetilde\nabla u|^2$. The
substitution $u=1/\widehat r$ gives $u_a=-\widehat r_a/\widehat r^2$
and
\begin{equation}
    -\widehat r\,\widehat r_{ab}+2\widehat r_a\widehat r_b
    +\widehat r^2e_{ab}=\frac1{u^3}\,h^E_{ab}.
    \label{eq:polar-hessian-substitution}
\end{equation}
By \eqref{eq:dual-domain-identity} and
\eqref{eq:dual-spacelike-identity}, the two factors in the radial
formulas of $\N(\widehat\kappa,\widehat\epsilon)$ are
$\widehat\epsilon+\widehat\kappa\widehat r^2=D/u^2$ and
$\widehat r^2(\widehat\epsilon+\widehat\kappa\widehat r^2)
+\widehat\epsilon|\widetilde\nabla\widehat r|^2=D_1/u^4$. This is
where the exchange of parameters is forced: $u=1/\widehat r$ turns
$\epsilon+\kappa u^2$ into $(\kappa+\epsilon\widehat r^2)/\widehat r^2$.

Inserting these into \eqref{eq:spaceform-radial-metric} and
\eqref{eq:spaceform-radial-second-form} for $\widehat r$, and using
\eqref{eq:polar-hessian-substitution}, gives
\[
    \widehat g_{ab}
    =\frac1D\Bigl(e_{ab}+\frac{\kappa u_au_b}{D}\Bigr),
    \qquad
    \widehat h_{ab}=\frac{h^E_{ab}}{\sqrt D\sqrt{D_1}}.
\]
By Proposition~\ref{prop:normal-metric-second-form}, the right-hand
side of the second identity is $h_{ab}$, so $\widehat h=h$. By the
same proposition,
$g^{ab}=D_1(h^E)^{ac}\bigl(e_{cd}+\kappa u_cu_d/D\bigr)(h^E)^{db}$,
hence
\[
    h_{ac}g^{cd}h_{db}
    =\frac1D\Bigl(e_{ab}+\frac{\kappa u_au_b}{D}\Bigr)
    =\widehat g_{ab}.
\]
Since $h_{ac}g^{cd}h_{db}=g(\mathcal W\partial_a,\mathcal W\partial_b)$,
this is the second identity. In matrix form $\widehat h=h$ and
$\widehat g=hg^{-1}h$, so
$\widehat{\mathcal W}=\widehat g^{-1}\widehat h=h^{-1}g=\mathcal W^{-1}$.
\end{proof}

\begin{remark}
Equivalently, by Proposition~\ref{prop:normal-shape-operator}, the
inverse shape operator of $M$ in normal coordinates and the shape
operator of $\widehat M$ in radial coordinates,
\eqref{eq:spaceform-normal-inverse-shape} and
\eqref{eq:spaceform-radial-shape}, are the same matrix-valued function
of $y$ after the substitution above. The identity
$P^*\widehat g=g(\mathcal W\cdot,\mathcal W\cdot)$ says that the
induced metric of $\widehat M$ pulls back to the third fundamental form
of $M$.
\end{remark}

\subsection{Radial functions and generalized support functions}
\label{subsec:dual-support-functions}

Write $r,u$ for the Euclidean radial and support functions
of $\Omega$, and $\widehat r,\widehat u$ for those of
$\Omega^*$. Euclidean polarity gives
\begin{equation}
    \widehat r(y)=\frac1{u(y)},
    \qquad
    \widehat u(z)=\frac1{r(z)}.
    \label{eq:dual-radial-support}
\end{equation}
At corresponding points, $y$ is the original Euclidean
normal direction and $z$ is the original radial direction.

Let $\bar u,\zeta$ be the generalized support function
and conformal factor on $M$. Write
$\widehat{\bar u},\widehat\zeta$ for the corresponding
quantities on $\widehat M$.

\begin{proposition}
\label{prop:dual-generalized-support}
At corresponding points $x\in M$ and
$\widehat x=P(x)\in\widehat M$,
\begin{equation}
    \widehat\zeta(\widehat x)=\bar u(x),
    \qquad
    \widehat{\bar u}(\widehat x)=\zeta(x).
    \label{eq:dual-generalized-support}
\end{equation}
\end{proposition}

\begin{proof}
In the common parameter $y$, $\bar u=u/\sqrt{\epsilon+\kappa u^2}$ and
$\zeta=(\epsilon+\kappa u^2+\kappa|\widetilde\nabla u|^2)^{-1/2}$. By
\eqref{eq:spaceform-conformal-data} and \eqref{eq:dual-domain-identity},
$\widehat\zeta=(\widehat\epsilon+\widehat\kappa\widehat r^2)^{-1/2}
=u/\sqrt{\epsilon+\kappa u^2}=\bar u$. By
\eqref{eq:spaceform-radial-support} and
\eqref{eq:dual-spacelike-identity},
$\widehat{\bar u}=\widehat r^2\bigl(\widehat r^2(\widehat\epsilon
+\widehat\kappa\widehat r^2)+\widehat\epsilon|\widetilde\nabla\widehat
r|^2\bigr)^{-1/2}=\zeta$.
\end{proof}

We summarize the results of this section.

\begin{theorem}[Polar duality]
\label{thm:polar-duality}
Let $\kappa,\epsilon\in\{1,-1\}$ with $\kappa+\epsilon\geq0$, and
let $M=\partial\Omega$ be an admissible hypersurface in
$\N(\kappa,\epsilon)$ as in
Section~\ref{subsec:dual-admissibility}. Then the following hold
at corresponding points $x\in M$ and
$\widehat x=P(x)\in\widehat M$.
\begin{enumerate}
    \item The curvature of the dual space is the signature of the
    original space and vice versa:
    $\widehat\kappa=\epsilon$, $\widehat\epsilon=\kappa$.
    \item $\widehat M\subset\N(\widehat\kappa,\widehat\epsilon)$ is
    admissible, and the construction applied to $\widehat M$
    returns $M$.
    \item The Euclidean radial function of the dual is the
    reciprocal of the Euclidean support function, and conversely:
    $\widehat r=u^{-1}$, $\widehat u=r^{-1}$.
    \item The conformal factor of the dual is the generalized
    support function, and conversely:
    $\widehat\zeta=\bar u$, $\widehat{\bar u}=\zeta$.
    \item The shape operators are inverse to each other:
    $P^*\widehat{\mathcal W}=\mathcal W^{-1}$, so
    $\widehat\lambda_i=1/\lambda_i$. Moreover
    $P^*\widehat h=h$, and $P^*\widehat g$ is the third fundamental
    form of $M$.
\end{enumerate}
The correspondence is summarized in Table~\ref{tab:duality}.
\end{theorem}

\begin{table}[tbp]
\centering
\[
\begin{array}{c|ccccccccc}
    & \text{curvature}
    & \text{signature}
    & z
    & \mathbf n
    & r
    & u
    & \bar u
    & \zeta
    & \lambda_i\\ \hline
    M
    & \kappa & \epsilon & z & \mathbf n
    & r & u & \bar u & \zeta & \lambda_i\\
    \widehat M
    & \epsilon & \kappa & \mathbf n & z
    & u^{-1} & r^{-1} & \zeta & \bar u & \lambda_i^{-1}
\end{array}
\]
\caption{The polar duality at corresponding points. The
columns $z$ and $\mathbf n$ are the Euclidean radial and normal
directions; the entries in the second row are the values of the
corresponding quantities of $\widehat M$ at $\widehat x$.}
\label{tab:duality}
\end{table}

\subsection{Duality of area and curvature integrals}
\label{subsec:dual-curvature-integrals}

For a smooth admissible hypersurface $M$, define
\begin{equation}
    \mathcal H_k(M)
    :=
    \int_M\sigma_k(\mathcal W)\,\dmu_g,
    \qquad 0\leq k\leq n,
    \label{eq:curvature-integrals-definition}
\end{equation}
where $\sigma_k$ is the unnormalized elementary symmetric
polynomial and $\sigma_0=1$. Thus $\mathcal H_0$ is area.
These quantities depend on the hypersurface and the
specified normal orientation; they do not require a
choice of an enclosed region.

\begin{theorem}[Duality of curvature integrals]
\label{thm:dual-curvature-integrals}
Let $M$ and $\widehat M$ be a smooth admissible polar pair
as above. Then
\begin{equation}
    P^*(d\mu_{\widehat g})
    =
    \sigma_n(\mathcal W)\,\dmu_g,
    \label{eq:dual-area-element}
\end{equation}
and
\begin{equation}
    \mathcal H_k(M)
    =
    \mathcal H_{n-k}(\widehat M),
    \qquad 0\leq k\leq n.
    \label{eq:dual-curvature-integrals}
\end{equation}
\end{theorem}

\begin{proof}
By \eqref{eq:dual-second-form}, in a $g$-orthonormal principal frame
the matrix of $P^*\widehat g$ is
$\operatorname{diag}(\lambda_1^2,\ldots,\lambda_n^2)$ with all
$\lambda_i>0$, which gives \eqref{eq:dual-area-element}. Since
\[
\sigma_{n-k}(\mathcal W^{-1})=\sigma_k(\mathcal W)/\sigma_n(\mathcal W)
\]
and $P^*\widehat{\mathcal W}=\mathcal W^{-1}$, it follows that
$P^*\bigl(\sigma_{n-k}(\widehat{\mathcal W})\,d\mu_{\widehat g}\bigr)
=\sigma_k(\mathcal W)\,\dmu_g$, and integration proves
\eqref{eq:dual-curvature-integrals}.
\end{proof}

\begin{remark}
In particular,
$\Area(\widehat M)=\int_M\sigma_n(\mathcal W)\,\dmu_g$. We do not
identify the curvature integrals $\mathcal H_k$ with quermassintegrals
here; see Section~\ref{sec:blaschke-santalo}.
\end{remark}

\section{Dual parabolic and elliptic equations}
\label{sec:dual-pdes}

Throughout, $\kappa,\epsilon\in\{1,-1\}$, $\kappa+\epsilon\geq0$,
$\widehat\kappa=\epsilon$ and $\widehat\epsilon=\kappa$. Let $M(t)$ be
a smooth family of Euclidean strictly convex radial graphs in
$\N(\kappa,\epsilon)$ enclosing the origin, spacelike in the de Sitter
case, on the time interval under consideration; preservation of these
properties is not asserted. Flows are compared up to time-dependent
reparametrization, with the same time variable.

We consider a smooth speed $f=f(\mathcal W,\bar u,\zeta,r,u,\mathbf
n,z)$, where $r=|X|$, $u=\langle X,\mathbf n\rangle_E$, $\mathbf n$ is
the Euclidean outward unit normal and $z=X/|X|$, and where $f$ is
symmetric in the principal curvatures; explicit time dependence is
allowed and suppressed. With the normal $\nu$ of
Proposition~\ref{prop:second-fundamental-comparison} we write
\begin{equation}
    \partial_tX=\epsilon f\nu,
    \qquad\text{so that}\qquad \bar g(\partial_tX,\nu)=f.
    \label{eq:general-signed-flow}
\end{equation}

\subsection{Scalar equations}
\label{subsec:radial-flow-equation}
\label{subsec:support-flow-equation}

\begin{proposition}
\label{prop:radial-flow-equation}
\label{prop:support-flow-equation}
Up to reparametrization, \eqref{eq:general-signed-flow} is equivalent
to each of
\begin{align}
    \partial_t r
    &=\frac{f}{r}\sqrt{\epsilon+\kappa r^2}
    \sqrt{\epsilon r^2+\kappa r^4+\epsilon|\widetilde\nabla r|^2},
    \label{eq:radial-scalar-flow}\\
    \partial_tu
    &=f\sqrt{\epsilon+\kappa u^2}\sqrt{\epsilon+\kappa u^2+\kappa|\widetilde\nabla u|^2},
    \label{eq:support-scalar-flow}
\end{align}
for the radial function $r(z,t)$ and, in the strictly convex case,
the Euclidean support function $u(y,t)$. The first requires only a
radial graph, spacelike if $\epsilon=-1$.
\end{proposition}

\begin{proof}
At fixed $z$, $\partial_tX=r_t\partial_r$, and by
\eqref{eq:spaceform-radial-normal}
\[
\bar g(\partial_r,\nu)=r\bigl(\sqrt{\epsilon+\kappa r^2}
\sqrt{\epsilon r^2+\kappa r^4+\epsilon|\widetilde\nabla r|^2}\bigr)^{-1};
\]
matching normal components gives \eqref{eq:radial-scalar-flow}. In the
inverse Gauss parametrization $X(y,t)=uy+\widetilde\nabla u$ the
Euclidean normal $\mathbf n=y$ is fixed, so $u_t=\langle
X_t,y\rangle_E$. By \eqref{eq:projective-hypersurface-normal} and
\eqref{eq:zeta-in-euclidean-support},
\[
    \langle\nu,\mathbf n\rangle_E
    =\epsilon\sqrt{\epsilon+\kappa u^2}\sqrt{\epsilon+\kappa u^2+\kappa|\widetilde\nabla u|^2},
\]
which gives \eqref{eq:support-scalar-flow}. In both cases the
difference between the two velocities is tangent and is removed by a
reparametrization.
\end{proof}

\subsection{Duality of equations and flows}
\label{subsec:duality-equations-flows}

Let $\widehat M(t)=\partial\Omega(t)^*$ be the polar family, and at
corresponding points put
\begin{equation}
    f^\vee
    :=f\bigl(
        \widehat{\mathcal W}^{-1},
        \widehat\zeta,
        \widehat{\bar u},
        \widehat u^{-1},
        \widehat r^{-1},
        \widehat z,
        \widehat{\mathbf n}
    \bigr),
    \label{eq:transformed-speed}
\end{equation}
where $\widehat u$ is the Euclidean support value and
$\widehat{\bar u}$ the generalized support function of $\widehat M$.

\begin{theorem}[Duality of equations and flows]
\label{thm:dual-equations-flows}
For an admissible strictly convex polar pair, $f=0$ on $M$ if and only
if $f^\vee=0$ on $\widehat M$. For an admissible smooth family, the
flow \eqref{eq:general-signed-flow} is equivalent, up to
time-dependent reparametrization and with the same time variable, to
\begin{equation}
    \partial_t\widehat X
    =-\widehat\epsilon f^\vee\widehat\nu.
    \label{eq:dual-signed-flow}
\end{equation}
\end{theorem}

\begin{proof}
The stationary statement follows from
Theorem~\ref{thm:polar-duality}, which gives
$\mathcal W\leftrightarrow\widehat{\mathcal W}^{-1}$,
$\bar u=\widehat\zeta$, $\zeta=\widehat{\bar u}$,
$r=\widehat u^{-1}$, $u=\widehat r^{-1}$, $\mathbf n=\widehat z$ and
$z=\widehat{\mathbf n}$ at corresponding points. For the flow, the
original normal parameter $y$ is the dual radial parameter, and
$\widehat r_t=-u_t/u^2$ at fixed $y$. Rewriting the two factors in
\eqref{eq:support-scalar-flow} as in the proof of
Theorem~\ref{thm:dual-fundamental-forms} turns it into
\begin{equation}
    \widehat r_t
    =-\frac{f^\vee}{\widehat r}
    \sqrt{\widehat\epsilon+\widehat\kappa\widehat r^2}
    \sqrt{\widehat\epsilon\widehat r^2+\widehat\kappa\widehat r^4
          +\widehat\epsilon|\widetilde\nabla\widehat r|^2},
    \label{eq:dual-radial-scalar-flow}
\end{equation}
which by Proposition~\ref{prop:radial-flow-equation} is the radial
equation of \eqref{eq:dual-signed-flow}. The converse follows since
polarity is involutive.
\end{proof}

\begin{proposition}
\label{prop:dual-parabolicity}
\label{subsec:duality-parabolicity}
If
\begin{equation}
    \frac{\partial f}{\partial\lambda_i}<0,
    \qquad i=1,\ldots,n,
    \label{eq:decreasing-speed-condition}
\end{equation}
then \eqref{eq:radial-scalar-flow} is strictly forward parabolic, and
so is the dual equation \eqref{eq:dual-radial-scalar-flow}. For
stationary equations, strict monotonicity of $f$ in all principal
curvatures gives ellipticity, and this property is preserved by
duality.
\end{proposition}

\begin{proof}
The arguments of $f$ other than $\mathcal W$ depend only on $r$ and
$\widetilde\nabla r$, and by \eqref{eq:spaceform-radial-second-form}
the Hessian enters $h_{ij}$ through
$-rr_{ij}/\bigl(\sqrt{\epsilon+\kappa r^2}
\sqrt{\epsilon r^2+\kappa r^4+\epsilon|\widetilde\nabla r|^2}\bigr)$.
The factors cancel against those in \eqref{eq:radial-scalar-flow}, so
the principal coefficient is $a^{ij}=-f^{ij}$, where $f^{ij}$ is the
derivative of $f$ with respect to $h_{ij}$; it is positive definite by
\eqref{eq:decreasing-speed-condition}. Under curvature inversion,
$\partial(-f^\vee)/\partial\widehat\lambda_i
=\widehat\lambda_i^{-2}\,\partial f/\partial\lambda_i<0$, so the dual
signed speed $-f^\vee$ satisfies the same condition.
\end{proof}

\subsection{Dual curvature functions and locally constrained flows}
\label{subsec:dual-curvature-functions}
\label{subsec:dual-locally-constrained-flows}

For a smooth positive symmetric function $F$ on the positive cone
$\Gamma_+$, its dual curvature function is
\begin{equation}
    G(\mu_1,\ldots,\mu_n)
    :=\frac1{F(\mu_1^{-1},\ldots,\mu_n^{-1})}.
    \label{eq:dual-curvature-function}
\end{equation}
This operation is involutive, preserves homogeneity of degree one, and
$G_i(\mu)=F_i(\mu^{-1})/\bigl(\mu_i^2F(\mu^{-1})^2\bigr)$, so
increasing functions have increasing duals. From
$\sigma_j(\mu^{-1})=\sigma_{n-j}(\mu)/\sigma_n(\mu)$,
\begin{equation}
    F=\frac{\sigma_{k+1}}{\sigma_k}
    \ \Longrightarrow\
    G=\frac{\sigma_{n-k}}{\sigma_{n-k-1}},
    \qquad
    F=\sigma_k^{1/k}
    \ \Longrightarrow\
    G=\Bigl(\frac{\sigma_n}{\sigma_{n-k}}\Bigr)^{1/k}.
    \label{eq:dual-quotient-function}
\end{equation}
By Theorem~\ref{thm:dual-equations-flows}, the flows
\begin{equation}
\begin{gathered}
    \partial_tX=-\epsilon F(\mathcal W)\nu
    \ \longleftrightarrow\
    \partial_t\widehat X
        =\frac{\widehat\epsilon}{G(\widehat{\mathcal W})}\widehat\nu,
    \\
    \partial_tX=\frac{\epsilon}{F(\mathcal W)}\nu
    \ \longleftrightarrow\
    \partial_t\widehat X
        =-\widehat\epsilon G(\widehat{\mathcal W})\widehat\nu
\end{gathered}
    \label{eq:dual-direct-inverse-flows}
\end{equation}
are dual, and if $F_i>0$ all four are forward parabolic. For a flow
written without the signature factor, $\partial_tX=v\nu$, the dual
coefficient is $\widehat v=-\epsilon\widehat\epsilon\,v^\vee$; the
factor $\epsilon\widehat\epsilon$ is $1$ for the spherical pair and
$-1$ for the hyperbolic--de Sitter pair, and it is part of the
normal speed, not a change of time.

Now let $F$ be in addition homogeneous of degree one and strictly
increasing, and put $c_F:=F(1,\ldots,1)$. We consider the locally
constrained curvature flow, introduced for $F=H$ in~\cite{GuanLi2015}
and studied for fully nonlinear $F$ in~\cite{CGLS}, and the locally
constrained inverse-curvature flow of~\cite{BrendleGuanLi,GuanLi2026}; see
also~\cite{GuanLi2009,GuanLi2021} and the survey~\cite{GuanLiSurvey}:
\begin{equation}
    \partial_tX
    =\epsilon\bigl(c_F\zeta-F(\mathcal W)\bar u\bigr)\nu,
    \qquad
    \partial_tX
    =\epsilon\Bigl(\frac{\zeta}{F(\mathcal W)}-\frac{\bar u}{c_F}\Bigr)\nu.
    \label{eq:guan-li-curvature-model}
\end{equation}
For $\epsilon=1$ these are the usual Riemannian forms. Coordinate
spheres are stationary for both, since there $\mathcal W=r^{-1}\Id$
and $\bar u=r\zeta$. Their curvature derivatives are $-\bar uF_i<0$
and $-\zeta F_i/F^2<0$, so both are strictly forward parabolic on the
admissible class; this concerns the equations, not preservation of
convexity or long-time existence.

\begin{proposition}[Duality of the two model types]
\label{prop:dual-guan-li-models}
Let $G$ be the dual of $F$ and $c_G:=G(1,\ldots,1)=c_F^{-1}$. On an
admissible smooth strictly convex polar pair, the curvature model in
\eqref{eq:guan-li-curvature-model} is dual to
\begin{equation}
    \partial_t\widehat X
    =\widehat\epsilon\Bigl(
        \frac{\widehat\zeta}{G(\widehat{\mathcal W})}
        -\frac{\widehat{\bar u}}{c_G}
    \Bigr)\widehat\nu,
    \label{eq:dual-guan-li-inverse-model}
\end{equation}
and the inverse-curvature model in \eqref{eq:guan-li-curvature-model}
is dual to
$\partial_t\widehat X
=\widehat\epsilon\bigl(c_G\widehat\zeta
-G(\widehat{\mathcal W})\widehat{\bar u}\bigr)\widehat\nu$.
\end{proposition}

\begin{proof}
Under polarity $F(\mathcal W)\mapsto1/G(\widehat{\mathcal W})$,
$\bar u\mapsto\widehat\zeta$ and $\zeta\mapsto\widehat{\bar u}$. By
Theorem~\ref{thm:dual-equations-flows} the dual signed speed is
$-f^\vee$, and
$-\bigl(c_F\widehat{\bar u}-\widehat\zeta/G\bigr)
=\widehat\zeta/G-\widehat{\bar u}/c_G$,
$-\bigl(\widehat{\bar u}G-\widehat\zeta/c_F\bigr)
=c_G\widehat\zeta-G\widehat{\bar u}$.
\end{proof}

For $F_k=\sigma_{k+1}/\sigma_k$ with unnormalized $\sigma_j$, one has
$c_{F_k}=c_{n,k}:=(n-k)/(k+1)$, the dual is $F_{n-k-1}$, and
$c_{n,n-k-1}=1/c_{n,k}$. Thus the inverse-curvature model with $F_k$
is dual to the curvature model with $F_{n-k-1}$, and conversely. For
$F=H$ the mean curvature model is paired with the inverse-curvature
model for $\sigma_n/\sigma_{n-1}$; for $n>1$ the two models with
$F=H$ are not themselves a polar pair.

\section{A curvature flow in the sphere}
\label{sec:dual-horo}

In this section $\zeta=\cos\rho$ and $\bar u=\langle
\sin\rho\,\partial_\rho,\nu\rangle$. The origin is the pole of
the open hemisphere. For an admissible polar pair the condition of
Pan and Scheuer~\cite[Definition~1.1]{PanScheuer2025} on the
\emph{polar} is equivalent to
\begin{equation}\label{eq:dual-horo}
  \widehat\zeta\,\widehat{\mathcal W}
      \ge (1-\widehat{\bar u})\Id
  \quad\Longleftrightarrow\quad
  (1-\zeta)\mathcal W\le\bar u\Id .
\end{equation}
Indeed, the left side becomes $\bar u\mathcal W^{-1}\ge
(1-\zeta)\Id$ in a principal frame. In contrast, the first order
condition $\bar u+\zeta\ge1$ is unchanged by polarity.

\begin{theorem}[Theorem~\ref{mainthm:D}]\label{cor:PS}
Let $M_0$ be a smooth closed strictly convex hypersurface in
$\mathbb S^{n+1}_+$ enclosing the pole, with
$(1-\zeta)\mathcal W\le\bar u\Id$. Let $F$ be a smooth symmetric
curvature function on the positive cone, homogeneous of degree one,
with $F_i>0$ and $F(\Id)=1$. Suppose that $F$ and its dual $G$ are
concave. Then the flow
\[
      \partial_t X=(\zeta-\bar u F)\nu
\]
has a smooth strictly convex solution for all positive time, retains
the upper bound in \eqref{eq:dual-horo}, and converges smoothly to
a geodesic sphere centered at the pole.
\end{theorem}

\begin{proof}
By \eqref{eq:dual-horo}, $\widehat M_0$ is horo-convex. Since
$G(\Id)=1$, $G_i>0$ and its dual is $F$, we can apply
\cite[Theorems~1.3 and~3.3]{PanScheuer2025} to
\[
   \partial_t\widehat X
      =(\widehat\zeta/G-\widehat{\bar u})\widehat\nu.
\]
The polar solution remains horo-convex by the second of these results, hence strictly convex since
$\widehat{\bar u}\le\sin\widehat\rho<1$. It continues to enclose
the pole: at a minimum of $\widehat\rho$ while the pole is inside,
$\widehat{\mathcal W}\le\cot\widehat\rho\,\Id$ by contact with
the inner centered ball. Thus $G\le\cot\widehat\rho$ there,
$\widehat{\bar u}=\sin\widehat\rho$, and the minimum cannot decrease.
At the maximum the reverse comparison holds. The two initial
centered barriers therefore keep the family inside the chart and
away from the pole.

Taking polars for all time now gives the asserted flow by
Proposition~\ref{prop:dual-guan-li-models}. The inverse flow
converges smoothly to a centered sphere of radius $R\in(0,\pi/2)$.
Near this limit the Euclidean Gauss maps converge smoothly to a
diffeomorphism, so the polar formula $\widehat u^{-1}=r$ gives
smooth convergence to the centered sphere of radius $\pi/2-R$.
\end{proof}

For $F=F_k/c_{n,k}$ the unnormalized direct speed is obtained by
multiplying the displayed speed by $c_{n,k}$. This last change of
time only converts conventions. Polarity itself does not rescale
time. The upper bound alone does not imply strict spherical
convexity, and the theorem makes no assertion for nonconvex data.

\begin{remark}
Pan and Scheuer use the convergence of the inverse-type flow to prove
the quermassintegral inequalities for horo-convex domains in the
sphere~\cite{PanScheuer2025}. Luo, Wei and Zhou~\cite{LuoWeiZhou2026}
have since proved the full family of these inequalities for convex
domains in an open hemisphere, without a horo-convexity assumption, by a
globally constrained flow.
Theorem~\ref{cor:PS} is a statement about the flow: it identifies a
class of convex initial data, characterized by an upper curvature
bound, for which the curvature flow of~\cite{CGLS} converges.
\end{remark}

\begin{remark}[A first-order condition]
\label{rem:condition-S}
For star-shaped admissible data in the hemisphere, the polar flow in the
proof of Theorem~\ref{cor:PS} converges for curvature quotients $G$ under
the first-order Condition~(S),
$\widehat{\bar u}+\widehat\zeta\ge1$~\cite{GuanLi2026},
which is weaker than horo-convexity~\cite{GuanLi2026} and is self-dual by
Theorem~\ref{thm:polar-duality}. It cannot replace the hypothesis of
Theorem~\ref{cor:PS}, since the polar solution may lose strict convexity:
the blow-up examples of~\cite[Proposition~A.1]{LuoWeiZhou2026}, for
$F=c_{n,k}^{-1}\sigma_{k+1}/\sigma_k$ with $1\le k\le n-1$, can be chosen
to satisfy Condition~(S). For $k=0$, that is $F=H/n$, strict
convexity suffices~\cite{GuanLi2015,BrendleGuanLi,GuanLi2026}.
\end{remark}

\section{The hyperbolic--de Sitter pair: volumes and quermassintegrals}
\label{sec:blaschke-santalo}
\label{sec:radial-regions-volume}

The curvature integrals of Section~\ref{sec:spaceform-duality} are
defined on a hypersurface; an enclosed volume requires in addition a
choice of region. We specialize to a hyperbolic--de Sitter polar pair,
fix these choices, identify the dual region with a set of hyperplanes,
and prove the quermassintegral identities of Hu and
Li~\cite[Theorem~1.2]{HuLi2023} in the projective chart without using
flow convergence.

\subsection{Regions and volumes}
\label{subsec:choice-radial-region}

For the metric \eqref{eq:projective-polar-metric} the positive volume
density is
\begin{equation}
    dV_{\bar g}
    =
    \frac{r^n}{
        |\epsilon+\kappa r^2|^{(n+2)/2}
    }\,dr\,d\mu_e;
    \label{eq:ambient-radial-volume-density}
\end{equation}
in the Lorentzian case volume is defined with $\sqrt{|\det\bar g|}$.

Let $n\geq2$, and let $\Omega\in\mathcal K_o^{n+1}$ have smooth
strictly convex boundary $M$ and be compactly contained in the
Euclidean unit ball. The hyperbolic region is
$\operatorname{int}\Omega\subset\mathbb H^{n+1}=\N(-1,1)$, and the
selected dual de Sitter region is
\[
    \widehat\Omega:=\R^{n+1}\setminus\Omega^*
    =\{sz:z\in\Sn,\ \widehat r(z)<s<\infty\}\subset\N(1,-1),
    \qquad \widehat M:=\partial\Omega^*,
\]
where $\widehat r>1$ is the radial function of $\Omega^*$. In the closed slicing
$\widehat r=\coth\tau$ of Proposition~\ref{prop:models}, the region is
$\{0<t<\tau(z)\}$ in de Sitter time, and
\begin{equation}
    \Vol(\widehat\Omega)
    =\int_{\Sn}\int_{\widehat r(z)}^\infty
        \frac{s^n}{(s^2-1)^{(n+2)/2}}\,ds\,d\mu_e
    =\int_{\Sn}\int_0^{\tau(z)}\cosh^nt\,dt\,d\mu_e<\infty.
    \label{eq:desitter-time-volume}
\end{equation}
Thus $\widehat\Omega$ is the region between $\widehat M$ and the
limiting slice $t=0$, which corresponds to $r=\infty$ and is not
contained in the chart. Using a closed region instead of its interior
does not change any of the integrals below.

We retain the outward hyperbolic normal and the future-directed de
Sitter normal of Section~\ref{sec:projective-coordinates}. Along
$\widehat M$ the latter points towards increasing $t$, that is, out of
$\widehat\Omega=\{0<t<\tau(z)\}$ and into $\Omega^*$, opposite to the
Euclidean outward normal $\widehat{\mathbf n}$ of $\Omega^*$. Thus in both
models a variation with positive normal speed enlarges the selected
region.

\subsection{The dual region as a set of hyperplanes}
\label{subsec:crofton}

For $|v|>1$ put
\[
    L_v:=\{x\in\R^{n+1}:|x|<1,\ \langle x,v\rangle_E=1\}.
\]
This is a nonempty piece of an affine hyperplane, hence a totally
geodesic hyperplane of $\mathbb H^{n+1}$ by
Theorem~\ref{thm:totally-geodesic-correspondence}, and it does not
pass through the origin. Let $\mathcal L_o$ denote the set of totally
geodesic hyperplanes of $\mathbb H^{n+1}$ not through the origin.

\begin{proposition}
\label{prop:crofton}
The map $v\mapsto L_v$ is a bijection from the de Sitter chart
$U_{1,-1}=\{|v|>1\}$ onto $\mathcal L_o$, and
\[
    \widehat\Omega=\{v:|v|>1,\ L_v\cap\operatorname{int}\Omega\neq\emptyset\}.
\]
The push-forward $\mu$ of the de Sitter volume under this map is the
restriction to $\mathcal L_o$ of a measure on all hyperplanes that is
invariant under the isometries of $\mathbb H^{n+1}$. Consequently
\[
    \Vol(\widehat\Omega)
    =\mu\{L:L\cap\Omega\neq\emptyset\}
\]
depends only on the congruence class of $\Omega$, and not on the choice
of the origin in $\operatorname{int}\Omega$.
\end{proposition}

\begin{proof}
A hyperplane not through the origin can be written uniquely as
$\{\langle x,v\rangle_E=1\}$, and it meets the unit ball exactly when
$|v|>1$. This proves the first assertion.

If $v\notin\Omega^*$, there is $x\in\Omega$ with
$\langle x,v\rangle_E>1$. Since $\langle0,v\rangle_E=0$ and the
origin is interior, the segment from the origin to a nearby interior
point of $\Omega$ meets $L_v$ in $\operatorname{int}\Omega$. Moreover
$|v|>1$, because $\Omega^*$ contains the closed unit ball. Conversely,
if $L_v$ meets $\operatorname{int}\Omega$, points of $\Omega$ close to
the intersection satisfy $\langle x,v\rangle_E>1$, so $v\notin\Omega^*$.

For invariance, use the quadric model recalled in
Section~\ref{subsec:spherical-radial-specialization}:
\[
    X(x)=\frac{(1,x)}{\sqrt{1-|x|^2}},
    \qquad
    V(v)=\frac{(1,v)}{\sqrt{|v|^2-1}},
\]
which are isometries from $\N(-1,1)$ onto $\mathbb H^{n+1}$ and from
$\N(1,-1)$ onto the $T>0$ part of $\mathbb S^{n+1}_d$. Since
$\langle X(x),V(v)\rangle=(\langle x,v\rangle_E-1)/
\sqrt{(1-|x|^2)(|v|^2-1)}$, the hyperplane $L_v$ corresponds to
$V(v)^\perp\cap\mathbb H^{n+1}$. The map
$V\mapsto V^\perp\cap\mathbb H^{n+1}$ from $\mathbb S^{n+1}_d$ onto
all hyperplanes is two-to-one, with fibers $\{\pm V\}$, and it is
equivariant under the Lorentz group, which preserves de Sitter volume.
For a set $\mathcal S$ of hyperplanes let $\mathcal A\subset\mathbb
S^{n+1}_d$ be its preimage; $\mathcal A$ is invariant under
$V\mapsto-V$, which exchanges $\{T>0\}$ and $\{T<0\}$ and preserves
volume, and $\{T=0\}$, which corresponds to the hyperplanes through
the origin, has measure zero. Hence
$\mu(\mathcal S)=\frac12\Vol(\mathcal A)$, which is invariant.
\end{proof}

Up to normalization, the invariant measure of the hyperplanes meeting
a convex body is the quantity in Santal\'o's Crofton formula in
hyperbolic space~\cite{Santalo1976,GallegoNaveiraSolanes2004}, and the
identification of the space of hyperplanes of $\mathbb H^{n+1}$ with de
Sitter space is classical~\cite{RivinSchlenker2000}. In the hyperboloid
model the dual body is defined without reference to an interior
point~\cite[Remark~7]{HuLi2023}; Proposition~\ref{prop:crofton} shows
how this independence appears in the projective chart, where the
origin is distinguished. With
Theorem~\ref{thm:quermass-polar-identity}, which gives
$\mathcal A_{n-1}(\Omega)=n\Vol(\widehat\Omega)$, the de Sitter volume
of the dual body is thus, up to a dimensional constant, an
integral-geometric quermassintegral of $\Omega$. For hyperbolic simplices
the corresponding statement is in~\cite{SuarezPeiro2000}. For the volume
of the dual body only, this is an interpretation of the kind asked for
in~\cite[Section~3]{HuLi2023}; Crofton formulas in Lorentzian and
pseudo-Riemannian space forms are established
in~\cite{SolanesTeufel2005,BernigFaifmanSolanes2022}. The identity is the
hyperbolic counterpart of the spherical identity
$U_1(K)=\frac12-V_n(K^*)$ of~\cite[(20)]{GaoHugSchneider2003}.

\subsection{Quermassintegrals and their first variations}
\label{subsec:quermassintegral-normalization}

Let $\mathcal O$ denote either selected region,
$\mathcal O=\operatorname{int}\Omega\subset\mathbb H^{n+1}$ or
$\mathcal O=\widehat\Omega\subset\N(1,-1)$, and let $\Sigma$ be its
curved boundary, $\Sigma=M$ or $\Sigma=\widehat M$ respectively; the
limiting slice $t=0$ of $\widehat\Omega$ is not part of $\Sigma$.
We use a separate letter because $\widehat\Omega$ is not a convex body.
Define
\begin{align}
    \mathcal A_{-1}(\mathcal O)
    &:=\Vol(\mathcal O),\qquad
    \mathcal A_0(\mathcal O):=\mathcal H_0(\Sigma),
    \label{eq:quermass-base-values}\\
    \mathcal A_1(\mathcal O)
    &:=\mathcal H_1(\Sigma)-n\Vol(\mathcal O),
    \label{eq:quermass-first-value}\\
    \mathcal A_k(\mathcal O)
    &:=\mathcal H_k(\Sigma)
      -\frac{n-k+1}{k-1}\mathcal A_{k-2}(\mathcal O),
      \qquad 2\leq k\leq n.
    \label{eq:quermass-recursion}
\end{align}
Here $\mathcal H_k(\Sigma)=\int_\Sigma\sigma_k\,\dmu_g$, with
unnormalized elementary symmetric functions. The minus sign
is the same in the two models because $\epsilon\kappa=-1$
for both hyperbolic and de Sitter space.
The separate definition of $\mathcal A_1$ is necessary;
the recurrence \eqref{eq:quermass-recursion} does not apply at
$k=1$.

For comparison with the normalization $W_j$ in
\cite{HuLi2023}, these definitions give
\[
    \mathcal A_{-1}=W_0,
    \qquad
    \mathcal A_k=(n+1)\binom nk W_{k+1},
    \qquad 0\leq k\leq n.
\]
Under this dictionary, the identities
\eqref{eq:quermass-polar-identity}--\eqref{eq:quermass-polar-dual-volume}
below are those of~\cite[Theorem~1.2]{HuLi2023}: with
$j=k+1$, \eqref{eq:quermass-polar-identity} becomes
$(j+1)W_j(\Omega)-(n+1-j)W_{n-j}(\widehat\Omega)=\mathrm{const}$, and
\eqref{eq:quermass-polar-dual-volume} is the case $j=n$, where their
constant vanishes.

\begin{proposition}[First variation]
\label{prop:quermass-first-variation}
Under a smooth normal variation $\partial_sX=v\nu$,
\begin{align}
    \frac{d}{ds}\mathcal A_{-1}(\mathcal O_s)
    &=\int_{\Sigma_s}v\,\dmu_g,
    \label{eq:quermass-volume-variation}\\
    \frac{d}{ds}\mathcal A_k(\mathcal O_s)
    &=(k+1)\int_{\Sigma_s}v\sigma_{k+1}\,\dmu_g,
      \qquad 0\leq k\leq n,
    \label{eq:quermass-variation}
\end{align}
with $\sigma_{n+1}:=0$; in particular $\mathcal A_n(\mathcal O_s)$ is constant.
In the de Sitter case, the variation is required to remain
spacelike and inside the chosen patch.
\end{proposition}

\begin{proof}
For the hyperbolic region, the volume formula is the usual
outward first variation. For the de Sitter region, its time
description is $0<t<\tau(z)$, and positive future normal
velocity increases this region. Differentiating its radial
volume integral gives the same formula
\eqref{eq:quermass-volume-variation}.

For either ambient signature, a variation $v\nu$ satisfies
\[
    \partial_s g_{ij}=2vh_{ij},\qquad
    \partial_s\mathcal W^i{}_j
    =-\epsilon\nabla^i\nabla_jv
      -v(\mathcal W^2)^i{}_j
      -\epsilon\kappa v\delta^i_j.
\]
Using the divergence-free Newton transformations and
integrating the Hessian term, one obtains
\begin{equation}
    \frac{d}{ds}\mathcal H_k(\Sigma_s)
    =(k+1)\int_{\Sigma_s}v\sigma_{k+1}\,\dmu_g
      +(n-k+1)\int_{\Sigma_s}v\sigma_{k-1}\,\dmu_g
    \label{eq:curvature-integral-variation-hyperbolic-desitter}
\end{equation}
for $1\leq k\leq n$, since $\epsilon\kappa=-1$; here $\sigma_{n+1}=0$.
Also, $\frac{d}{ds}\mathcal H_0=\int v\sigma_1\,\dmu_g$.
The volume term in $\mathcal A_1$ cancels the second term
of \eqref{eq:curvature-integral-variation-hyperbolic-desitter}
when $k=1$. The remaining assertions follow inductively
from \eqref{eq:quermass-recursion}.
\end{proof}

Define the dual quermassintegrals by
\begin{equation}
    \widehat{\mathcal A}_k(\Omega)
    :=\mathcal A_k(\widehat\Omega),
    \qquad -1\leq k\leq n.
    \label{eq:dual-quermass-definition}
\end{equation}
These are obtained from
\eqref{eq:quermass-base-values}--\eqref{eq:quermass-recursion} with
$\mathcal H_k(\widehat M)=\mathcal H_{n-k}(M)$; for example
$\widehat{\mathcal A}_0(\Omega)=\mathcal H_n(M)$
(Theorem~\ref{thm:dual-curvature-integrals}). Note that
$\widehat{\mathcal A}_{-1}(\Omega)=\Vol(\widehat\Omega)$ is the volume
of the selected de Sitter exterior, not that of the Euclidean polar
body.

\subsection{A first-variation identity for polar pairs}
\label{subsec:quermass-polar-identity}
The following identities are due to Hu and Li: the invariance is
\cite[Lemma~4.1]{HuLi2023}, and the constants are computed in the proof
of~\cite[Theorem~1.2]{HuLi2023} along the harmonic mean curvature flow,
using its convergence to a round point~\cite{YuDual}. We give an
elementary proof that uses no curvature flow.
\begin{theorem}[{Hu--Li~\cite[Theorem~1.2]{HuLi2023}}]
\label{thm:quermass-polar-identity}
For $0\leq k\leq n-2$,
\begin{equation}
    (n-k-1)\mathcal A_k(\Omega)
    -(k+1)\widehat{\mathcal A}_{n-k-2}(\Omega)
    =C_{n,k},
    \label{eq:quermass-polar-identity}
\end{equation}
where $C_{n,k}$ depends only on $n$ and $k$; its value is given in
Corollary~\ref{cor:gbc}.
The endpoint identities are
\begin{align}
    n\mathcal A_{-1}(\Omega)
    -\widehat{\mathcal A}_{n-1}(\Omega)
    &=C_{n,-1},
    \label{eq:quermass-polar-volume-endpoint}\\
    \mathcal A_{n-1}(\Omega)
    &=n\Vol(\widehat\Omega).
    \label{eq:quermass-polar-dual-volume}
\end{align}
\end{theorem}

\begin{proof}
Consider any smooth admissible variation $\partial_sX=f\nu$ in
hyperbolic space. By Theorem~\ref{thm:dual-equations-flows} with
$\epsilon=1$ and $\widehat\epsilon=-1$, its polar family has velocity
$(f\circ P^{-1})\widehat\nu$ up to a tangential term.

Put $j=n-k-2$. First variation and curvature-integral duality
give
\begin{align*}
    \frac{d}{ds}\mathcal A_k(\Omega_s)
    &=(k+1)\int_{M_s}f\sigma_{k+1}\,\dmu_g,\\
    \frac{d}{ds}\widehat{\mathcal A}_j(\Omega_s)
    &=(j+1)\int_{\widehat M_s}
        (f\circ P^{-1})\widehat\sigma_{j+1}
        \,d\mu_{\widehat g}\\
    &=(n-k-1)\int_{M_s}f\sigma_{k+1}\,\dmu_g.
\end{align*}
The derivative of the left-hand side of
\eqref{eq:quermass-polar-identity} therefore vanishes.
Using the volume variation in place of the corresponding
quermassintegral variation proves the same assertion for
both endpoint expressions.

To see that each constant is independent of $\Omega$, fix a
Euclidean ball of radius $a\in(0,1)$ centered at the origin and
interpolate support functions by $u_s=(1-s)u_\Omega+sa$,
$0\leq s\leq1$.
The curvature-radius tensor remains positive definite.
The corresponding Minkowski interpolations remain compactly
contained in the unit ball and contain the origin in their
interiors. Their polar boundaries remain admissible by
Proposition~\ref{prop:dual-admissibility}. Thus every expression has
the same value as for the ball of radius $a$.

Finally, shrink this ball to the origin. Its hyperbolic
$\mathcal A_{n-1}$ tends to zero. The polar boundary has
projective radius $a^{-1}\to\infty$, and its selected de Sitter
volume tends to zero. Hence the constant in the last endpoint
expression is zero, proving
\eqref{eq:quermass-polar-dual-volume}.
\end{proof}

\begin{remark}
The minus sign in \eqref{eq:quermass-polar-identity} follows
from our positive de Sitter volume and future normal
conventions: the original and dual quermassintegral
variations have the same sign. Thus their weighted
\emph{difference} is constant. The corresponding spherical
calculation, with the interiors selected in both hemispheres,
instead gives a weighted sum.
\end{remark}

The case $k=n$ of Proposition~\ref{prop:quermass-first-variation} is
the Gauss--Bonnet--Chern formula, and the same limit as in the proof of
Theorem~\ref{thm:quermass-polar-identity} determines all constants. For
$0\leq j\leq n$ put
\[
    c_{n,j}:=0\quad(j\text{ odd}),
    \qquad
    c_{n,j}:=(-1)^{j/2}\prod_{i=1}^{j/2}\frac{n-2i+1}{2i-1}\,
             |\mathbb S^n|\quad(j\text{ even}),
\]
so that $c_{n,0}=|\mathbb S^n|$, and $c_{n,n}=(-1)^{n/2}|\mathbb S^n|$
for even $n$.

\begin{corollary}[Constants and the Gauss--Bonnet--Chern formula]
\label{cor:gbc}
In the setting of Theorem~\ref{thm:quermass-polar-identity},
\begin{equation}
    \mathcal A_n(\Omega)=|\mathbb S^n|,
    \qquad
    \widehat{\mathcal A}_n(\Omega)=c_{n,n},
    \label{eq:gbc}
\end{equation}
and
\[
    C_{n,k}=-(k+1)\,c_{n,n-k-2}\quad(0\leq k\leq n-2),
    \qquad
    C_{n,-1}=-c_{n,n-1}.
\]
In particular $C_{n,k}=0$ exactly when $n-k$ is odd, $-1\leq k\leq n-2$.
\end{corollary}

\begin{proof}
By Proposition~\ref{prop:quermass-first-variation} with $k=n$ and its
polar counterpart, $\mathcal A_n(\Omega)$ and
$\widehat{\mathcal A}_n(\Omega)$ are constant along the path of support
functions in the proof of Theorem~\ref{thm:quermass-polar-identity}.
So all quantities may be evaluated for a centered ball of Euclidean
radius $a$, and we let $a\to0$.

The ball is a geodesic ball of radius $\rho$, $\tanh\rho=a$, with
principal curvatures $\coth\rho$ and area $\sinh^n\rho\,|\mathbb S^n|$.
Hence $\mathcal H_k=\binom nk\cosh^k\rho\,\sinh^{n-k}\rho\,|\mathbb S^n|$
tends to $0$ for $k<n$ and to $|\mathbb S^n|$ for $k=n$, and the volume
tends to $0$. By \eqref{eq:quermass-base-values}--\eqref{eq:quermass-recursion},
$\mathcal A_k\to0$ for $-1\leq k\leq n-1$ and $\mathcal A_n\to|\mathbb S^n|$.

The polar boundary is the coordinate sphere $\widehat r=1/a$, the slice
$t=\tau$ with $\coth\tau=1/a$. By Remark~\ref{rem:coordinate-spheres} its
principal curvatures equal $a\to0$, its area is
$\cosh^n\tau\,|\mathbb S^n|\to|\mathbb S^n|$, and
$\Vol(\widehat\Omega)\to0$ by \eqref{eq:desitter-time-volume}. Hence
$\mathcal H_0\to|\mathbb S^n|$ and $\mathcal H_k\to0$ for $k\geq1$, and
the recursion gives $\widehat{\mathcal A}_0\to|\mathbb S^n|$,
$\widehat{\mathcal A}_1\to0$ and
$\widehat{\mathcal A}_j\to-\frac{n-j+1}{j-1}\widehat{\mathcal A}_{j-2}$,
that is, $\widehat{\mathcal A}_j\to c_{n,j}$. Inserting these limits
into \eqref{eq:quermass-polar-identity} and
\eqref{eq:quermass-polar-volume-endpoint} gives the constants.
\end{proof}

\begin{remark}
\label{rem:gbc}
The first identity in \eqref{eq:gbc} is the Gauss--Bonnet--Chern
formula for convex domains in $\mathbb H^{n+1}$; in the normalization
of~\cite{HuLi2023} it reads $W_{n+1}(\Omega)=|\mathbb S^n|/(n+1)$. It is
the self-paired case $k=n$ of the first-variation mechanism behind
Theorem~\ref{thm:quermass-polar-identity}: the variation of
$\mathcal A_n$ involves $\sigma_{n+1}=0$. The second identity is its de
Sitter counterpart. By Theorem~\ref{thm:dual-curvature-integrals} it is
again an identity for the curvature integrals of $M$; the parity of $n$
enters exactly as in the Gauss--Bonnet--Chern theorem, and the constants
$C_{n,k}$ are $-(k+1)$ times the de Sitter quermassintegrals
$c_{n,n-k-2}$ of the totally geodesic slice $t=0$, the polar of the origin. For $n=2$ both identities in
\eqref{eq:gbc} reduce to $|\widehat M|=|M|+4\pi$
(Remark~\ref{rem:dimension-two}).

The first identity is used in~\cite[proof of Theorem~1.5]{HuLi2023}, in
the form $W_{n+1}=\omega_n/(n+1)$, with reference
to~\cite{Chern1944,Chern1945,Solanes2006}. The values $c_{n,j}$ agree,
under the dictionary of Section~\ref{subsec:quermassintegral-normalization},
with the limits of the de Sitter quermassintegrals of coordinate slices
computed in~\cite[proof of Theorem~1.2]{HuLi2023}. There the constant of
the invariant functional is displayed with a plus sign; with the minus
sign of the functional it is $-(n+1-j)$ times that limit, which
corresponds to the value of $C_{n,k}$ above under the same dictionary. For $n=2$, for example, the hyperbolic--de
Sitter functional $2W_1(\Omega)-2W_1(\widehat\Omega)$ equals
$\frac23\bigl(|M|-|\widehat M|\bigr)=-\frac{8\pi}3$ by
Remark~\ref{rem:dimension-two}.
\end{remark}

\begin{remark}
\label{rem:dimension-two}
For $n=2$, $\mathcal A_1=\mathcal H_1-2\Vol$, and
\eqref{eq:quermass-polar-dual-volume} reads
\[
    \int_{\partial\Omega}H\,\dmu_g
    =2\bigl(\Vol(\Omega)+\Vol(\widehat\Omega)\bigr),
    \qquad H=\sigma_1(\mathcal W).
\]
Together with $|\partial\Omega^*|_{\widehat g}=|\partial\Omega|+4\pi$,
which follows from Theorem~\ref{thm:dual-curvature-integrals} and the
Gauss--Bonnet theorem (Corollary~\ref{cor:gbc} with $n=2$), this expresses the two quantities of
Santal\'o's problem on total mean curvature and area in
$\mathbb H^3$~\cite{Santalo1963} through the volumes and areas of a
polar pair. The quantity
$-\Vol(\widehat\Omega)=\Vol(\Omega)-\frac12\int_{\partial\Omega}H\,\dmu_g$
is the dual volume used in the study of hyperbolic
$3$-manifolds~\cite{Mazzoli2021}.
\end{remark}

\section*{Acknowledgments}
This work was initiated to answer a question from Professor Pengfei Guan in 2019.
The initial draft circulated around 2024.
The author thanks Pengfei Guan and Xiangwen Zhang for many motivational conversations. 
The author also thanks the Centre de recherches math\'ematiques (CRM) and McGill
University for their hospitality, and
the CRM and the Simons Foundation for their support during his visit as
a CRM-Simons professor in 2024.

\end{document}